\documentclass[reqno,11pt]{amsart}
\usepackage{amsmath,amscd,amsthm,amsfonts,amssymb,mathrsfs}
\usepackage{xcolor}
\usepackage[colorlinks,linkcolor=blue,citecolor=red,urlcolor=blue,
  pdfauthor={Jie Cao},pdftitle={Almost sure frequency independence of the transport exponents of Sturmian Hamiltonians}]{hyperref}
\numberwithin{equation}{section}
\allowdisplaybreaks[4]
\theoremstyle{plain}
\newcommand{\N}{{\mathbb N}}
\newcommand{\Z}{{\mathbb Z}}

\newcommand{\R}{{\mathbb R}}

\newcommand{\Q}{{\mathbb Q}}

\newcommand{\D}{\mathbf{D}}

\newcommand{\p}{\mathbf P}

\newcommand{\M}{\mathbf{M}}

\newtheorem{theorem}{Theorem}[section]
\newtheorem{proposition}[theorem]{Proposition}
\newtheorem{lemma}[theorem]{Lemma}
\newtheorem{remark}[theorem]{Remark}
\newtheorem{definition}[theorem]{Definition}

\allowdisplaybreaks

\begin{document}
	\title{Almost sure frequency independence of the transport exponents of Sturmian Hamiltonians}

	\author{Jie CAO}
	\address[J. Cao]{Center for Applied Mathematics, KL-AAGDM, Tianjin University, Tianjin 300071, P. R. China.}
	\email{jcao@tju.edu.cn}

	\begin{abstract}
		We identify a set $\mathbb{I}\subset[0,1]\setminus\Q$ of full Lebesgue measure such that, for every $(\alpha,\lambda,\theta)\in\mathbb{I}\times[24,\infty)\times\mathbb{T}$, the time-averaged transport exponents $\mathcal{T}^+_{u}(\alpha,\lambda,\theta)$ and $\mathcal{T}^-_{u}(\alpha,\lambda,\theta)$ of the Sturmian Hamiltonian $H_{\alpha,\lambda,\theta}$ coincide and are independent of $\alpha$ and $\theta$. We denote their common value by $\mathcal{T}(\lambda)$ and determine its exact asymptotic behavior as $\lambda\to\infty$. In the process, we answer a question of Damanik, Gorodetski, Liu and Qu (J. Funct. Anal. 269, 2015) and give a partial answer to a question of Damanik and Gorodetski (Comm. Math. Phys. 337, 2015).
	\end{abstract}

	\maketitle

	\section{Introduction}
	In this paper, we study the transport exponents of one-dimensional discrete
	Schr\"odinger operators with Sturmian potentials. These operators act on $\ell^2(\Z)$ by
	\begin{equation*}
		(H_{\alpha,\lambda,\theta}\psi)_n:=\psi_{n+1}+\psi_{n-1}+\lambda \chi_{[1-\alpha,1)}(n\alpha+\theta\pmod 1)\psi_n,
	\end{equation*}
	where $\alpha\in[0,1]\setminus\Q$ is the \emph{frequency}, $\lambda>0$ is the \emph{coupling constant}, and $\theta\in\mathbb T=\R/\Z$ is the \emph{phase}. Here $\chi_A$ denotes the indicator function of $A$. The spectrum of $H_{\alpha,\lambda,\theta}$ is independent of $\theta$ \cite{BIST1989}. We denote it by $\Sigma_{\alpha,\lambda}$. It is a Cantor set of Lebesgue measure zero.


	Since $H_{\alpha,\lambda,\theta}$ has purely singular continuous spectrum \cite{DKL2000}, the RAGE theorem \cite[Theorem XI.115]{RS1979} motivates the study of time-averaged quantities for the evolution $e^{-itH_{\alpha,\lambda,\theta}}\psi$ of an initial state $\psi\in\ell^2(\Z)$ (see, for example, \cite{La1996,DT2010}). For $p>0$, the $p$th moment of the position operator along the evolution of $\delta_0$ is
	\begin{equation*}
		\langle |X|^{p}\rangle(t):=\sum_{n\in\Z}|n|^{p}\,
		\big|\big\langle e^{-itH_{\alpha,\lambda,\theta}}\delta_{0},\delta_{n}
		\big\rangle\big|^{2},
		\qquad t>0 .
	\end{equation*}
	For a locally integrable function $f$ on $(0,\infty)$ and $T>0$, we define its time average, whenever the integral converges, by
	\begin{equation*}
		\langle\,f\,\rangle(T):
		=\frac{2}{T}\int_{0}^{\infty}e^{-2t/T}f(t)\,dt .
	\end{equation*}
	The time-averaged upper and lower transport exponents are then defined by
	\begin{equation*}
		\tilde\beta^{+}(\alpha,\lambda,\theta,p)
		=\limsup_{T\to\infty}\frac{\log\langle\!\langle|X|^{p}\rangle\!\rangle(T)}
		{p\,\log T},
		\qquad
		\tilde\beta^{-}(\alpha,\lambda,\theta,p)
		=\liminf_{T\to\infty}\frac{\log\langle\!\langle|X|^{p}\rangle\!\rangle(T)}
		{p\,\log T}.
	\end{equation*}
	Both exponents take values in $[0,1]$ and are nondecreasing in $p$. Hence the
	endpoint exponents
	$$
	\mathcal{T}_{\ell}^{\pm}(\alpha,\lambda,\theta):=\lim_{p\to0}\tilde\beta^{\pm}(\alpha,\lambda,\theta,p),
	\qquad
	\mathcal{T}_{u}^{\pm}(\alpha,\lambda,\theta):=\lim_{p\to\infty}\tilde\beta^{\pm}(\alpha,\lambda,\theta,p)
	$$
	are well defined. An exponent of one corresponds to ballistic transport, and an exponent of $1/2$ to diffusive transport. Dynamical localization implies that the transport exponents vanish.

	Anomalous transport has long been expected in one-dimensional quasicrystals. For the Fibonacci Hamiltonian, corresponding to $\alpha=(\sqrt{5}-1)/2$, the picture is nearly complete (see \cite{DGY2016} and the earlier works \cite{DKL2000,DT2003,DT2007,DT2008,DG2015-1}). More recently, Cao and Yu \cite{CY2026} used the thermodynamic formalism to study transport exponents at large coupling for Sturmian Hamiltonians with eventually periodic continued fraction expansions. They introduced a pressure function to relate several spectral characteristics.

	Damanik, Gorodetski, Liu and Qu \cite{DGLQ2015} considered general Sturmian Hamiltonians and obtained two-sided bounds on the upper transport exponents under suitable arithmetic assumptions on $\alpha$. In this paper, we establish lower bounds without imposing any arithmetic restriction on $\alpha$. The precise estimates appear in Proposition \ref{lower-bound-transport}. Since their formulation requires some additional notation, we first state the main consequences.

	Our first result concerns the almost sure behavior of the transport exponents.
	\begin{theorem}\label{main-result-1}
There exist a set $\mathbb{I}\subset[0,1]\setminus\Q$ of full Lebesgue measure and a function $\mathcal{T}:[24,\infty)\to\R$ with the following properties.

		$(1)$ For any $(\alpha,\lambda,\theta)\in\mathbb{I}\times[24,\infty)\times\mathbb{T}$, we have
		\begin{equation*}
			\mathcal{T}_u^{+}(\alpha,\lambda,\theta)=\mathcal{T}^-_u(\alpha,\lambda,\theta)=\mathcal{T}(\lambda).
		\end{equation*}

		$(2)$ The function $\mathcal{T}$ is Lipschitz continuous on every bounded subinterval of $[24,\infty)$, and
		\begin{equation*}
			\lim_{\lambda\to\infty}\mathcal{T}(\lambda)\cdot\log\lambda=\frac{\pi^2}{12\log\frac{1+\sqrt{5}}{2}}.
		\end{equation*}
	\end{theorem}
	\begin{remark}
		{\rm (1) For each $\lambda\geq24$, part (1) shows that $\mathcal{T}^+_u$ and $\mathcal{T}^-_u$ coincide and are independent of the frequency and the phase on $\mathbb I\times\mathbb T$. The full-measure set $\mathbb I$ can be chosen independently of $\lambda$. This gives a partial answer to \cite[Question 6.6]{DG2015}.

			(2) Part (2) gives the exact large-coupling asymptotics of $\mathcal{T}^{\pm}_{u}$. In particular, the constant $\pi^2/(12\log((1+\sqrt{5})/2))$ in \cite[Theorem 1.1]{DGLQ2015} is sharp. This answers the question raised there about the sharpness of the bound.
		}
	\end{remark}

	In \cite{CQ2023}, we proved that the dimensions of the spectrum and of the density of states measure (DOS) $\mathcal{N}_{\alpha,\lambda}$ are almost surely constant for each $\lambda\ge24$. Our second result relates these two dimensions to the transport exponents. For the definitions of the dimensions of sets and measures, see \cite{Fa1997}.

	\begin{proposition}\label{main-result-2}
For any $\lambda\geq24$, there exists a $C^1$ function $\p_{\lambda}:\R^+\to\R$ such that the following hold:

		$(1)$ For every $(\alpha,\lambda)\in\mathbb{I}\times[24,\infty)$, the DOS $\mathcal{N}_{\alpha,\lambda}$ is exact-dimensional and
		\begin{equation*}
			\dim_H\mathcal{N}_{\alpha,\lambda}=\dim_P\mathcal{N}_{\alpha,\lambda}=
			-\frac{\p_{\lambda}(0)}{\p'_{\lambda}(0)}.
		\end{equation*}

		$(2)$ For every $(\alpha,\lambda)\in\mathbb{I}\times[24,\infty)$, the Hausdorff and box dimensions of $\Sigma_{\alpha,\lambda}$ coincide, and there exists $s\in(0,\dim_H\Sigma_{\alpha,\lambda})$ such that
		\begin{equation*}
			\dim_H\Sigma_{\alpha,\lambda}=\dim_B\Sigma_{\alpha,\lambda}
			=-\frac{\p_{\lambda}(0)}{\p'_{\lambda}(s)}.
		\end{equation*}

		$(3)$ For every $(\alpha,\lambda,\theta)\in\mathbb{I}\times[24,\infty)\times\mathbb{T}$, we have
		\begin{equation}\label{3}
			\mathcal{T}_u^{+}(\alpha,\lambda,\theta)=\mathcal{T}_u^-(\alpha,\lambda,\theta)=-\frac{\p_{\lambda}(0)}{\lim\limits_{s\to\infty}\p'_{\lambda}(s)}.
		\end{equation}

		$(4)$ For every $(\alpha,\lambda,\theta)\in\mathbb{I}\times[24,\infty)\times\mathbb{T}$, we have
		\begin{equation}\label{4}
			\dim_H\mathcal{N}_{\alpha,\lambda}<\dim_H\Sigma_{\alpha,\lambda}<\mathcal{T}_u^{\pm}(\alpha,\lambda,\theta).
		\end{equation}

		$(5)$ There exist constants $0<\rho_{d}\leq\rho_{D}\leq\rho_{\mathcal{T}}$ such that, for all $(\alpha,\theta)\in\mathbb{I}\times\mathbb{T}$,
		\begin{align}
			&\lim_{\lambda\to\infty}\dim_H\mathcal{N}_{\alpha,\lambda}\cdot\log\lambda=\rho_{d},\quad \lim_{\lambda\to\infty}\dim_H\Sigma_{\alpha,\lambda}\cdot\log\lambda=\rho_{D},\label{5-1}\\
			& \lim_{\lambda\to\infty}\mathcal{T}_u^{\pm}(\alpha,\lambda,\theta)\cdot\log\lambda=\rho_{\mathcal{T}}=\pi^2/(12\log((1+\sqrt{5})/2)).\label{5-2}
		\end{align}
	\end{proposition}
\begin{remark}\label{remark-2}
(1) We can determine the function $\mathbf{P}_{\lambda}$, which is called the relativized pressure function, and its properties can be found in \cite{CQ2023,CQ2026}. The derivative of relativized pressure function $\mathbf{P}_{\lambda}$ exhibits profound connections to the interrelations between $\dim_H\mathcal{N}_{\alpha,\lambda},\,\dim_H\Sigma_{\alpha,\lambda}$ and $\mathcal{T}^{\pm}(\alpha,\lambda,\theta)$.	

(2) The dimension statements in (1) and (2) are due to Cao and Qu \cite[Theorems 1.3 and 1.1]{CQ2023}. The first equality in \eqref{3} is Theorem \ref{main-result-1}(1). The second equality, which expresses the transport exponent in terms of the asymptotic slope of the pressure, is new. The limits in \eqref{5-1} were established in \cite[Theorems 1.3(3) and 1.1(3)]{CQ2023}, and \eqref{5-2} follows from Theorem \ref{main-result-1}(2).

(3) The first inequality in \eqref{4} is precisely Simon's conjecture for this family. Here we relate all three spectral characteristics through the pressure function.
\end{remark}

The paper is organized as follows. Section \ref{sec-spectrum} describes the covering structure of the spectrum and collects the results needed below. Section \ref{lower-transport} relates the length of the longest spectral generating band to lower bounds on the transport exponents and proves Theorem \ref{main-result-1} and Proposition \ref{main-result-2}. Section \ref{Proof of upper-bound-matrix} establishes polynomial bounds on transfer matrices. Section \ref{bounded-lemma} proves Lemma \ref{bounded}.

\medskip
\noindent{\bf AI Use Statement:} The author declares that no AI tools of any form were used in this research.

	\section{Structure of the spectrum of the Sturmian Hamiltonian}\label{sec-spectrum}

	In this section, we describe the structure of the spectrum, introduce a symbolic space that codes it, and recall the results used in the sequel.
	\subsection{The covering structure of the spectrum}\label{sec-spectrum-1}

	Following \cite{LW2004,Ra1997}, we describe the covering structure of $\Sigma_{\alpha,\lambda}$. Recall that the Sturmian potential is given by $v_k=\lambda\chi_{[1-\alpha,1)}(k\alpha+\theta\pmod 1)$. Since the spectrum is independent of $\theta$, we take $\theta=0$ when constructing the spectral coverings.

	Let $\alpha\in[0,1]\setminus\Q$ have continued fraction expansion $[a_1,a_2,\ldots]$, where we omit the initial zero. The convergents $p_n/q_n$ of $\alpha$ are determined by
	\begin{align}\label{q-n}
		\begin{cases}
			p_{-1}=1,\, p_0=0,\quad  &p_{n+1}=a_{n+1}p_n+p_{n-1},\ n\geq0, \\
			q_{-1}=0,\, q_0=1,\quad &q_{n+1}=a_{n+1}q_n+q_{n-1},\ n\geq0.
		\end{cases}
	\end{align}
	For $n\ge1$ and $E\in\R$, the \emph{transfer matrix} $\M_n(E)$ over the first $q_n$ sites is defined by
	\begin{equation*}
		\M_n(E):= \left[%
		\begin{array}{cc}
			E-v_{q_n} & -1 \\
			1 & 0%
		\end{array}%
		\right] \left[%
		\begin{array}{cc}
			E-v_{q_n-1} & -1 \\
			1 & 0%
		\end{array}%
		\right] \cdots \left[%
		\begin{array}{cc}
			E-v_1 & -1 \\
			1 & 0%
		\end{array}%
		\right].
	\end{equation*}
	The matrices satisfy the recursion $\M_{n+1}(E)=\M_{n-1}(E)\M_{n}^{a_{n+1}}(E)$ for $n\geq0$, with initial conditions
	\begin{equation}\label{M-0-1}
		\begin{array}{l}
			\M_{-1}(E):= \left[%
			\begin{array}{cc}
				1 & -\lambda \\
				0 & 1%
			\end{array}%
			\right]%
		\end{array}
		\ \ \ \text{ and }\ \ \
		\begin{array}{l}
			\M_{0}(E):= \left[%
			\begin{array}{cc}
				E & -1 \\
				1 & 0%
			\end{array}%
			\right].%
		\end{array}%
	\end{equation}

	For $n\ge0$ and $p\ge-1$, define $$h_{(n,p)}(E):=\mathrm{tr} (
	\M_{n-1}(E) \M_n^p(E))\quad \text{and}\quad
	\sigma_{(n,p)}:=\{E\in\mathbb{R}:|h_{(n,p)}(E)|\leq2\},
	$$
	where $\mathrm{tr}$ denotes the trace. For $n\ge0$, write
	$$x_{n}(E):=\mathrm{tr}(\M_n(E))=h_{(n+1,0)}(E),\quad y_{n}(E):=\mathrm{tr}(\M_{n-1}(E)\M_n(E))=h_{(n,1)}(E),$$
	and put $x_{-1}=2$. The trace polynomials extend to complex energies and satisfy the following invariant for $n\geq-1$ and $z\in\mathbb C$.
\begin{equation}\label{invarint}
			x_{n}^2(z)+y^2_{n+1}(z)+x_{n+1}^2(z)-x_{n}(z)y_{n+1}(z)x_{n+1}(z)=\lambda^2+4.
\end{equation}

	For every $n\ge0$, we have
	\begin{equation*}
		\left(\sigma_{(n+2,0)}\cup\sigma_{(n+1,0)}\right)\subset
		\left(\sigma_{(n+1,0)}\cup\sigma_{(n,0)}\right)\quad\text{and}\quad
		\Sigma_{\alpha,\lambda}=\bigcap_{n\ge0}\left(\sigma_{(n+1,0)}
		\cup\sigma_{(n,0)}\right).
	\end{equation*}
	The sets $\sigma_{(n,p)}$ used below are finite unions of disjoint intervals, called \emph{bands}. We regard $\sigma_{(0,0)}=\R$ as the initial covering. On each of the spectral generating bands $B$ defined below, the corresponding polynomial $h_{(n,p)}$ is monotone and maps $B$ onto $[-2,2]$. We call $h_{(n,p)}$ the \emph{generating polynomial} of $B$.

	The sets $\sigma_{(n+1,0)}\cup\sigma_{(n,0)}$, $n\ge0$, form a decreasing sequence of coverings of $\Sigma_{\alpha,\lambda}$. Consecutive coverings share the set $\sigma_{(n+1,0)}$. For $\lambda>4$, we can refine these coverings to remove the resulting redundancy.

	\begin{definition}[\protect\cite{LW2004,Ra1997}]\label{def-band}
		For $\lambda>4$ and $n\ge0$, we distinguish three types of bands.

		An $(n,\mathbf{1})$-type band is a band of $\sigma_{(n,1)}$ contained in a band of $\sigma_{(n,0)}$.

		An $(n,\mathbf{2})$-type band is a band of $\sigma_{(n+1,0)}$ contained in a band of $\sigma_{(n,-1)}$.

		An $(n,\mathbf{3})$-type band is a band of $\sigma_{(n+1,0)}$ contained in a band of $\sigma_{(n,0)}$.
	\end{definition}

	We call these bands \emph{spectral generating bands of order $n$}. At each order they are pairwise disjoint. For $n\ge0$, let
	\begin{equation*}
		{\mathcal{B}}_n:=\{B: B \text{ is a spectral generating band of
			order } n\}.
	\end{equation*}
	The generating polynomial of a band of order $n$ is $y_n$ for type $\mathbf{1}$ and $x_n$ for types $\mathbf{2}$ and $\mathbf{3}$.

	The following proposition describes the covering structure of $\Sigma_{\alpha,\lambda}$.

	\begin{proposition}[\protect\cite{LW2004,Ra1997}]\label{basic-struc}
		Fix $\alpha\in[0,1]\setminus\Q$ and $\lambda>4$. Then the following statements hold.

		(1) For any $n\ge0$,
		$
		\sigma_{(n+2,0)}\cup\sigma_{(n+1,0)}\subset \bigcup_{B\in{%
				\mathcal{B}}_n}B \subset
		\sigma_{(n+1,0)}\cup\sigma_{(n,0)}.
		$ Thus the coverings $\{\mathcal B_n:n\ge0\}$ are nested, and
		\begin{equation*}
			\Sigma_{\alpha,\lambda}=\bigcap_{n\ge0} \bigcup_{B\in{\mathcal{B}}_n}B.
		\end{equation*}

		(2) Any $(n,\mathbf{1})$-type band contains
		exactly one band in ${\mathcal{B}}_{n+1}$, which is of $(n+1,\mathbf{%
			2})$-type.

		(3) Any $(n,\mathbf{2})$-type band contains
		$2a_{n+1}+1$ bands in ${\mathcal{B}}_{n+1}$, $a_{n+1}+1$ of which
		are of $(n+1,\mathbf{1})$-type and $a_{n+1}$ of which are of $(n+1,\mathbf{3}%
		)$-type. Moreover, the $(n+1,\mathbf{1})$-type bands interlace the $(n+1,\mathbf{3})$-type bands.

		(4) Any $(n,\mathbf{3})$-type band contains
		$2a_{n+1}-1$ bands in ${\mathcal{B}}_{n+1}$, $a_{n+1}$ of which
		are of $(n+1,\mathbf{1})$-type and $a_{n+1}-1$ of which are of $(n+1,\mathbf{%
			3})$-type. Moreover, the $(n+1,\mathbf{1})$-type bands interlace the $(n+1,%
		\mathbf{3})$-type bands.
	\end{proposition}

	Thus $\{\mathcal{B}_n:n\ge0\}$ forms a natural sequence of coverings of $\Sigma_{\alpha,\lambda}$ \cite{LPW2007,LW2005}.

	\begin{remark}\label{B-n}
		There are exactly two spectral generating bands of order $0$. The band $\sigma_{(0,1)}=[\lambda-2,\lambda+2]$ is of type $(0,\mathbf{1})$ and has generating polynomial $h_{(0,1)}(E)=E-\lambda$. The band $\sigma_{(1,0)}=[-2,2]$ is of type $(0,\mathbf{3})$ and has generating polynomial $h_{(1,0)}(E)=E$. Thus
		\begin{equation}\label{B-0}
			{\mathcal{B}}_0=\{[\lambda-2,\lambda+2], [-2,2]\}.
		\end{equation}
	\end{remark}

	\subsection{The symbolic space and the coding of \texorpdfstring{$\Sigma_{\alpha,\lambda}$}{the spectrum}}\label{sec-spectrum-2}

	We describe the coding of $\Sigma_{\alpha,\lambda}$ developed in \cite{CQ2023,Qu2016,Qu2018}, following the notation of \cite{CQ2023}.

	\subsubsection{The symbolic space \texorpdfstring{$\Omega^\alpha$}{of admissible sequences}}

	For each $\alpha\in[0,1]\setminus\Q$, we first construct a symbolic space $\Omega^\alpha$ that codes the spectrum $\Sigma_{\alpha,\lambda}$.

	For each $n\in\N$, define the alphabet $\mathscr A_n$ by
	\begin{equation*}
		\mathscr{A}_n:=\{(\mathbf{1},i)_n:i=1,\cdots,n+1\}\cup \{(\mathbf{2}%
		,1)_n\}\cup \{(\mathbf{3},i)_n:i=1,\cdots,n\}.
	\end{equation*}
	Then $\#\mathscr{A}_n=2n+2$. For $e=(\mathbf{t},i)_n\in\mathscr{A}_n$, we call $\mathbf{t}$ the \emph{type} of $e$ and write $\mathbf{t}(e):=\mathbf{t}$.

	Fix $m\in\N$. Given $\mathbf{t}\in\{\mathbf{1},\mathbf{2},\mathbf{3}\}$ and $\hat e\in\mathscr{A}_m$, we say that $\mathbf{t}\hat e$ is \emph{admissible}, and write $\mathbf{t}\to\hat e$, if
	\begin{align}\label{admissible-T-A}
		({\mathbf{t}},\hat e)\in& \{(\mathbf{1},(\mathbf{2},1)_m)\}\cup  \notag \\
		&\{(\mathbf{2},(\mathbf{1},i)_m): 1\le i\le m+1\}\cup \{(\mathbf{2},(\mathbf{%
			3},i)_m): 1\le i\le m\}\cup \\
		&\{(\mathbf{3},(\mathbf{1},i)_m):1\le i\le m\}\cup \{(\mathbf{3},(\mathbf{3}%
		,i)_m):1\le i\le m-1\}.  \notag
	\end{align}
	For $e\in\mathscr A_n$ and $\hat e\in\mathscr A_m$, we call $e\hat e$ \emph{admissible}, and write $e\to\hat e$, according to the rule
	\begin{equation}\label{admissible-A-A}
		e\to\hat e\quad\Longleftrightarrow\quad\mathbf t(e)\to\hat e.
	\end{equation}

	For each irrational $\alpha=[a_1,a_2,\ldots]$, define the \emph{symbolic space} $\Omega^\alpha$ by
	\begin{equation}\label{Omega^alpha}
		\Omega^{\alpha}:=\Big\{x=x_0x_1x_2\cdots \in\{\mathbf{1},\mathbf{3}\}\times\prod_{n=1}^%
		\infty {\mathscr A}_{a_n}: x_n\to x_{n+1}, n\ge0 \Big\}.
	\end{equation}
	For $x\in\Omega^\alpha$ and $n\ge0$, write $x|_n:=x_0x_1\cdots x_n$ and let
	\begin{equation*}
		\Omega^{\alpha}_{n}:=\{x|_n: x\in \Omega^{\alpha}\}\ \ \text{ and }\ \
		\Omega^{\alpha}_{\ast}:=\bigcup_{n\ge 0} \Omega^{\alpha}_{n}.
	\end{equation*}

	\subsubsection{The coding map \texorpdfstring{$\pi^\alpha_\lambda$}{for the spectrum}}

	\label{sec-coding-map} We now explain how $\Omega^\alpha$ codes $\Sigma_{\alpha,\lambda}$ for $\lambda>4$ and $\alpha\in[0,1]\setminus\Q$.

	First, let $B_{\mathbf{1}}=[\lambda-2,\lambda+2]$ and $B_{\mathbf{3}}=[-2,2]$. By \eqref{B-0}, $\mathcal{B}_0=\{B_w:w\in\Omega_0^\alpha\}$.

	Suppose that $n\ge1$, that $B_w$ has been defined for every $w\in\Omega_{n-1}^\alpha$, and that
	$
	{\mathcal{B}}_{n-1}=\{B_w: w\in
	\Omega_{n-1}^{\alpha}\}.
	$
	Given $w\in\Omega_n^\alpha$, write
	$
	w^{\prime }:=w|_{n-1}, w_n:=(\mathbf{t},j)_{a_n},
	$
	and define $B_w$ to be the $j$th band of type $(n,\mathbf t)$ in $B_{w^\prime}$, counting from the left. By Proposition \ref{basic-struc}(2)--(4), $B_w$ is well defined for every $w\in\Omega_n^\alpha$, and
	$
	{\mathcal{B}}_{n}=\{B_w: w\in
	\Omega_{n}^\alpha\}.
	$

	By induction, $\Omega_n^\alpha$ codes all bands in $\mathcal{B}_n$. We may therefore define the natural map $\pi^\alpha_\lambda:\Omega^\alpha\to\Sigma_{\alpha,\lambda}$ by
	\begin{equation*}
		\pi^{\alpha}_\lambda(x):=\bigcap_{n\ge 0} B_{x|_n}.
	\end{equation*}
	The intersection consists of a single point, since the bands are nested and the spectrum contains no nondegenerate interval. By Proposition \ref{basic-struc} and the disjointness of the bands at each order, $\pi^\alpha_\lambda$ is a bijection. Thus $\Omega^\alpha$ is a \emph{coding} of $\Sigma_{\alpha,\lambda}$. For a finite word $w$, we write $\mathbf t(w)$ for its final type (the initial symbol itself at order zero) and $h_w$ for the generating polynomial of $B_w$.

	\subsection{Useful results for Sturmian Hamiltonians}

	We collect several estimates that will be used in the proofs below.

We first recall the bounded distortion property \cite[Corollary 3.2]{LQW2014}.
	\begin{proposition}[\cite{LQW2014}]\label{bounded distortion}
		Let $\lambda>20$. For every $\alpha\in[0,1]\setminus\Q$ and every spectral generating band $B$ with generating polynomial $h_B$, the constant $\xi_0=4\exp(180\lambda)$ satisfies
		\begin{equation*}
			\xi_0^{-1}\leq|h_B'(x)|\cdot|B|\leq  \xi_0,\quad\ \forall\ x\in B.
		\end{equation*}
	\end{proposition}

The next estimates follow from Proposition \ref{bounded distortion} and the derivative bounds in \cite[Lemma 3.1]{DGLQ2015}. In \eqref{compare-1} we use $a_{n+1}+2$ uniformly in place of the three possible denominators $p\in\{a_{n+1},a_{n+1}+1,a_{n+1}+2\}$ of \cite[Lemma 6.1]{CQ2023}. This changes only the comparison constant, since $\sin(l\pi/p)$ is comparable to $\min(l,p-l)/p$ and $1\le l<p$.
	\begin{lemma}[\cite{LQW2014}]\label{compare-polynomial}
		Let $\lambda\ge24$. There exists a constant $\xi_1=\xi_1(\lambda)>\xi_0$ such that the following estimates hold for every irrational $\alpha=[a_1,a_2,\ldots]$, every $w\in\Omega^\alpha_n$, and every $we\in\Omega^\alpha_{n+1}$ with $e=(\mathbf{t},l)_{a_{n+1}}$. If $\mathbf{t}\ne\mathbf{2}$, then
		\begin{equation}\label{compare-1}
			\xi_1^{-1}(a_{n+1}+2)\csc^2\frac{l\pi}{a_{n+1}+2}\le \frac{|B^{\alpha}_{w}|}{|B^{\alpha}_{we}|}\leq
			\xi_1(a_{n+1}+2)\csc^2\frac{l\pi}{a_{n+1}+2}.
		\end{equation}
		If $e=(\mathbf{2},1)_{a_{n+1}}$, then
		\begin{equation*}\label{compare-2}
			\xi_1^{-1}(\lambda/5)^{a_{n+1}}\le\frac{|B_{w}|}{|B_{we}|}\le \xi_1(5\lambda)^{a_{n+1}}.
		\end{equation*}
	\end{lemma}
	\begin{remark}\label{remark-compare}
		The ratio $|B_{we}|/|B_w|$ decays exponentially in $a_{n+1}$ when $\mathbf{t}(e)=\mathbf{2}$ and only polynomially otherwise.
	\end{remark}

	We also use the bounded covariation property \cite[Theorem 3.3]{LQW2014}, in the form given in \cite[Proposition 2.18]{CQ2023}.
	\begin{proposition}[\cite{LQW2014}]\label{bco-cor}
		For $\lambda\ge24$ there exists a constant $\xi_2=\xi_2(\lambda)>1$ such that for any $\alpha,\beta\in[0,1]\setminus\Q$ and any $w,wu\in\Omega_*^\alpha$, $\tilde w,\tilde wu\in\Omega_*^\beta$, we have
		\begin{equation*}
			\xi_2^{-1}\frac{|B^\alpha_{wu}|}{|B^\alpha_w|}\le
			\frac{|B^\beta_{\tilde w u}|}{|B^\beta_{\tilde w}|}\le \xi_2
			\frac{|B^\alpha_{wu}|}{|B^\alpha_w|}.
		\end{equation*}
	\end{proposition}

	The following upper bound is a consequence of \cite[Proposition 4.8(c), (30)]{DGLQ2015} and Proposition \ref{bounded distortion}.
	\begin{proposition}[\cite{DGLQ2015}]\label{upper-bound-trans}
		Let $\lambda>20$. If $\lim_{k\to\infty}k^{-1}\log q_k$ exists and is finite, then, for every $\theta\in\mathbb T$,
		\begin{equation*}
			\mathcal{T}^{-}_{u}(\alpha,\lambda,\theta)\leq\mathcal{T}^+_{u}(\alpha,\lambda,\theta)\leq\frac{\lim_{k\to\infty}\frac{1}{k}\log q_k}{-\limsup_{k\to\infty}\frac{1}{k}\log|B^{\max}_k|},
		\end{equation*}
where $B^{\max}_k\in\mathcal B_k$ denotes the longest band satisfying $|B^{\max}_k|=\max\{|B|:B\in\mathcal B_k\}$.
	\end{proposition}
The following Proposition see \cite{CQ2026}.
\begin{proposition}[\cite{CQ2026}]\label{limit-longest-band}
Let $\lambda\geq24$. There exist a set $\mathbb{I}\subset[0,1]\setminus\Q$ of full Lebesgue measure and a $C^1$ and strict convexity function such that for every $\alpha\in\mathbb I$,
\begin{align*}
\lim\limits_{k\to\infty}\frac{1}{k}\log|B_{k}^{\max}|=\lim\limits_{s\to\infty}\mathbf{P}'_{\lambda}(s).
\end{align*}
Moreover, for each bounded interval $J\subset[24,\infty)$ there exists $C=C(J)>0$ such that for all $\lambda_1,\lambda_2\in J$,
\begin{equation*}
\left|\lim\limits_{s\to\infty}\mathbf{P}'_{\lambda_1}(s)-\lim\limits_{s\to\infty}\mathbf{P}'_{\lambda_2}(s)\right|\leq C|\lambda_1-\lambda_2|.
\end{equation*}
\end{proposition}
\begin{remark}
(1) For every $\alpha\in\mathbb{I}$, we have $
\lim\limits_{n\to\infty}\log q_n/n=\gamma.$

(2) In view of Propositions \ref{upper-bound-trans} and \ref{limit-longest-band}, it remains to establish the lower bounds for $\mathcal{T}_u^-$ and $\mathcal{T}_u^+$ stated in Proposition \ref{lower-bound-transport}.
\end{remark}
	\section{Lower bounds for the transport exponents}\label{lower-transport}

	In this section, we establish the following lower bounds for the transport exponents.
	\begin{theorem}\label{lower-bound-transport}
		Let $\lambda\geq24$, $\alpha=[a_1,a_2,\ldots]\in[0,1]\setminus\Q$, and $\theta\in\mathbb T$. Then the following statements hold.

		$(1)$ We have
		\begin{equation*}
			\mathcal{T}^+_{u}(\alpha,\lambda,\theta)\geq\liminf_{k\to\infty}\frac{\log q_k}{-\log |B^{\max}_k|}.
		\end{equation*}

		$(2)$ We have
		\begin{equation*}
			\mathcal{T}^-_{u}(\alpha,\lambda,\theta)\geq\liminf_{k\to\infty}\frac{\log q_k}{\log q_{k+1}}\cdot\liminf_{k\to\infty}\frac{\log q_k}{-\log |B^{\max}_k|}.
		\end{equation*}
	\end{theorem}

	For each $\omega\in\Omega^{\alpha}$ and $k\ge0$, the spectral generating band $B_{\omega|_k}$ is a connected component of $\{E\in\R:|h_{\omega|_k}(E)|\le2\}$, where $h_{\omega|_k}$ is either $x_k$ or $y_k$. Let $D_{\omega|_k}$ denote the connected component of $\{z\in\mathbb{C}:|h_{\omega|_k}(z)|\le2\}$ containing $B_{\omega|_k}$.

	The following lemma is \cite[Lemma 4.6]{DGLQ2015} with $\delta=0$.
	\begin{lemma}\label{l.components}
		$(1)$ For every $\omega\in\Omega^{\alpha}$ and $k\ge0$, $D_{\omega|_k}$ contains a unique zero $z_{\omega|_k}$ of its generating polynomial $h_{\omega|_k}$.

		$(2)$ Set $\sigma_j:=\{z\in\mathbb{C}:|x_j(z)|\leq2\}$ for $j\ge-1$. Then, for every $k\ge0$,
		\begin{equation*}
			\sigma_k\cup \sigma_{k+1} \subseteq \bigcup_{\omega\in \Omega^{\alpha}}D_{\omega|_k} \subseteq \sigma_{k-1} \cup
			\sigma_{k}.
		\end{equation*}
	\end{lemma}

	Fix $k\in\N$ and choose an admissible word $w\in\Omega^{\alpha}_k$ such that $B_w=B^{\max}_k$. By Lemma \ref{l.components}(1), $D_w$ contains a unique zero of $h_w$, which we denote by $z_w$.
	\begin{remark}
		Although $B_w$ is a longest band of order $k$, its parent $B_{w|_{k-1}}$ need not be a longest band of order $k-1$.
	\end{remark}

	We now state a polynomial upper bound for the transfer matrices. Throughout the paper, $\|\cdot\|$ denotes the Euclidean operator norm.
	\begin{proposition}\label{upper-bound-matrix}
		For every $\lambda\geq24$, there exist constants $C,\xi>1$, depending only on $\lambda$, such that, for every irrational $\alpha\in(0,1)$, every $k\in\N$, every $w\in\Omega^\alpha_k$ with $B_w=B_k^{\max}$, every $z\in D_w$, and every $\theta\in\mathbb T$,
		\begin{equation}\label{upper-bound-matrix-fourmula}
			\|\M(n;\lambda,\alpha,\theta,z)\|\leq C|n|^{\xi},\quad 1\leq |n|\leq q_k.
		\end{equation}
		Here the transfer matrices are defined by
		\begin{equation*}
			\M(n;\lambda,\alpha,\theta,z):=\begin{cases}
				T(n;\lambda,\alpha,\theta,z)\cdots T(1;\lambda,\alpha,\theta,z)\quad &n\geq1,\\
				T(n;\lambda,\alpha,\theta,z)^{-1}\cdots T(-1;\lambda,\alpha,\theta,z)^{-1}\quad &n\leq-1,
			\end{cases}
		\end{equation*}
		and
		\begin{equation*}
			T(m;\lambda,\alpha,\theta,z):=
			\begin{pmatrix}
				z-\lambda\chi_{[1-\alpha,1)}(m\alpha+\theta
				\mod 1) & -1 \\
				1 & 0
			\end{pmatrix}.
		\end{equation*}
	\end{proposition}
	Proposition \ref{upper-bound-matrix} does not require bounded density of $\alpha$. We will prove it in Section \ref{Proof of upper-bound-matrix}.
	\begin{proof}[Proof of Theorem \ref{lower-bound-transport}]
		By Parseval's identity \cite[Lemma 3.2]{KKL2003} (see also \cite[Proposition 1.6.10]{DF2022}),
		\begin{equation*}
			\begin{aligned}
			 &2\pi\int_0^\infty e^{-2t/T}|\langle\delta_n,e^{-itH_{\alpha,\lambda,\theta}}\delta_0\rangle|^2\,dt=\int_{-\infty}^\infty |\langle\delta_n,(H_{\alpha,\lambda,\theta}-E-i/T)^{-1}\delta_0\rangle|^2\,dE.
			\end{aligned}
		\end{equation*}
		For the time-averaged outside probability
		\begin{equation*}
			\left\langle P(N,\cdot)\right\rangle (T)=\frac{2}{T}\int_{0}^{\infty}e^{-2t/T}\sum_{|n|\geq N}\left|\left\langle \delta_n,e^{-itH_{\alpha,\lambda,\theta}}\delta_0\right\rangle \right|^2dt,
		\end{equation*}
		we have
		\begin{equation}\label{outside-pro-2}
			\langle P(N,\cdot)\rangle(T)=\frac{1}{\pi T}\sum_{|n|\geq N}\int_{-\infty}^{\infty}|\langle\delta_n,(H_{\alpha,\lambda,\theta}-E-\frac{i}{T})^{-1}\delta_0\rangle|^2dE.
		\end{equation}
		We estimate the right-hand side of \eqref{outside-pro-2} using transfer matrices at complex energies.

		\textbf{Claim 1.} Let $N,k\in\N$. For every $T>0$ such that $I^N_k:=\{E\in\R:E+i/T\in B(z_w,r_k)\}$ is nonempty, we have
		\begin{align*}
			\langle P(N,\cdot)\rangle(T)
			&\geq\frac{1}{81\lambda^2\pi T}\int_{I^N_k}
			 \Big(\max_{\pm}\|\M(\pm N;\lambda,\alpha,\theta,E+i/T)\|\Big)^{-2}\,dE.
		\end{align*}
\noindent $\lhd$
			We follow the argument of \cite[Theorem 1]{DT2003}. Fix $N,k\in\N$ and $T>0$ with $I^N_k\neq\emptyset$. For $z=E+i/T$ with $E\in I^N_k$, let
			$$
			\phi=R(z)\delta_0=(H_{\alpha,\lambda,\theta}-zI)^{-1}\delta_0,
			\qquad
			\Phi(n)=(\phi(n+1),\phi(n))^T.
			$$
			The resolvent equation gives $\Phi(n)=T(n;\lambda,\alpha,\theta,z)\Phi(n-1)$ for $n\neq0$. Consequently,
			\begin{equation*}
				\begin{cases}
					\Phi(n)=\M(n;\lambda,\alpha,\theta,z)\cdot\Phi(0),\quad &n\geq1,\\
					\Phi(n-1)=\M(n;\lambda,\alpha,\theta,z)\cdot\Phi(-1),\quad &n\leq-1.
				\end{cases}
			\end{equation*}
			Since $\det T(m;\lambda,\alpha,\theta,z)=1$, we also have $\det\M(n;\lambda,\alpha,\theta,z)=1$. The two singular values are therefore reciprocal, so
			$$\|\M^{-1}(n;\lambda,\alpha,\theta,z)\|=
			\|\M(n;\lambda,\alpha,\theta,z)\|.$$
			Therefore,
			\begin{equation*}
				\begin{cases}
					\|\Phi(n)\|\geq\|\M(n;\lambda,\alpha,\theta,z)\|^{-1}\cdot\|\Phi(0)\|,\quad &n\geq1,\\
					\|\Phi(n-1)\|\geq\|\M(n;\lambda,\alpha,\theta,z)\|^{-1}\cdot\|\Phi(-1)\|,\quad &n\leq-1.
				\end{cases}
			\end{equation*}
			It follows that
			\begin{equation}\label{sum-phi-1}
				\begin{cases}
					|\phi(n+1)|^2+|\phi(n)|^2\geq\|\M(n;\lambda,\alpha,\theta,z)\|^{-2}(|\phi(1)|^2+|\phi(0)|^2),\ &n\geq1,\\
					|\phi(n)|^2+|\phi(n-1)|^2\geq\|\M(n;\lambda,\alpha,\theta,z)\|^{-2}(|\phi(-1)|^2+|\phi(0)|^2),\ &n\leq-1.
				\end{cases}
			\end{equation}

			At $n=0$, the resolvent equation reads
			\begin{equation*}
				\phi(1)+\phi(-1)+(\lambda\chi_{[1-\alpha,1)}(\theta\ \text{mod}\ 1)-z)\phi(0)=1.
			\end{equation*}
			Since $z\in B(z_w,r_k)$, we have $|z|\le |z_w|+r_k\le\lambda+3$. Thus $|\phi(1)|+|\phi(0)|+|\phi(-1)|\ge(\lambda+|z|)^{-1}\ge(3\lambda)^{-1}$. By the Cauchy--Schwarz inequality,
			\begin{equation}\label{sum-phi-2}
				|\phi(1)|^2+|\phi(0)|^2+|\phi(-1)|^2\geq\frac{1}{81\lambda^2}.
			\end{equation}
			Combining \eqref{sum-phi-1} and \eqref{sum-phi-2}, we obtain
			\begin{align*}
				\langle P(N,\cdot)\rangle(T)
				&=\frac{1}{\pi T}\sum_{|n|\geq N}\int_{\R}|\langle\delta_n,(H_{\alpha,\lambda,\theta}-E-\frac{i}{T})^{-1}\delta_0\rangle|^2dE=\frac{1}{\pi T}\int_{\mathbb{R}}\sum_{|n|\geq N}|\phi(n)|^2dE\\
				&\geq\frac{1}{\pi T}\int_{\mathbb{R}}\Big( |\phi(N+1)|^2+|\phi(N)|^2+|\phi(-N-1)|^2+|\phi(-N)|^2\Big)dE\\
				&\geq\frac{1}{81\lambda^2\pi T}\int_{I^N_k}
				 \Big(\max_{\pm}\|\M(\pm N;\lambda,\alpha,\theta,E+i/T)\|\Big)^{-2}\,dE.
			\end{align*}
			This proves the Claim 1.
\hfill $\rhd$

	For the proof of Proposition \ref{lower-bound-transport}, let $\lambda>20$ and set
$$
r_k:=|B^{\max}_k|/6\xi_0,\qquad
B(z_w,r_k):=\{z\in\mathbb C:|z-z_w|\le r_k\}.
$$

{\bf Claim 2:}	$B(z_w,r_k)\subseteq D_w$. 

\noindent $\lhd$	Indeed, for any spectral generating band $B_v$, the unique zero $z_v$ in $D_v$ lies in $B_v$ and is simple by Proposition \ref{bounded distortion}. Each component of $\{z\in\mathbb{C}:|h_v(z)|<2\}$ contained in $D_v$ maps properly onto $\{\zeta\in\mathbb{C}:|\zeta|<2\}$ under $h_v$, since the component is bounded and $|h_v|=2$ on its boundary. Each such component therefore contains a zero. By Lemma \ref{l.components}(1), there is only one such component, and the map has degree one. Thus $h_v$ is univalent on the interior of $D_v$.

Applying Koebe's quarter theorem to the inverse of $h_w$ at $0$, as in the proof of \cite[Proposition 4.8(a)]{DGLQ2015}, and using Proposition \ref{bounded distortion}, we obtain
$$
\{z:|z-z_w|<3r_k\}
\subseteq \left\{z:|z-z_w|<\frac{1}{2|h_w'(z_w)|}\right\}
\subseteq \operatorname{int}D_w.
$$
This proves the Claim 2.
\hfill $\rhd$

		We now prove (1) and (2). For arbitrary $\rho>0$, set
		\begin{equation*}
			s=\limsup_{k\to\infty}\frac{-\log |B^{\max}_k|}{\log q_k}+\rho=\limsup_{k\to\infty}\frac{-\log r_k}{\log q_k}+\rho.
		\end{equation*}
		If $s=\infty$, then $\liminf_k\log q_k/(-\log |B^{\max}_k|)=0$, and both bounds follow from nonnegativity. Otherwise $s>0$, since $r_k$ is bounded above. By the definition of $s$, we may choose $C_\lambda>0$ (also depending on $\alpha,\rho$) so that
		\begin{equation*}
			C_{\lambda}q_k^s\geq\frac{2}{ r_k},\quad\forall\ k\in\N.
		\end{equation*}

		Take $N=q_k$ and $T\geq C_{\lambda}N^s$. Then $1/T\leq r_k/2$, so $I^N_k$ contains $[z_w-r_k/4,z_w+r_k/4]$ and has length at least $r_k/2$. For $E\in I^N_k$ we have $E+i/T\in B(z_w,r_k)\subseteq D_w$ by Claim 2. Hence, for $\lambda\ge24$, Proposition \ref{upper-bound-matrix} gives
		\begin{equation}\label{matrix-estimate}
			\max_{\pm}\|\M(\pm N;\lambda,\alpha,\theta,E+i/T)\|\lesssim N^{\xi}\lesssim T^{\xi/s}.
		\end{equation}
By the Claim 1 and \eqref{matrix-estimate}, together with $r_k\ge 2/T$, give
		\begin{equation}\label{imp-lower-bound-1}
			\left\langle P(q_k,\cdot)\right\rangle (T)\gtrsim\frac{ r_k}{\lambda^2 T}T^{-\frac{2\xi}{s}}\gtrsim T^{-2-\frac{2\xi}{s}},\quad T\geq C_{\lambda}q_k^s.
		\end{equation}

		For each sufficiently large $T$, choose $k$ maximal subject to $C_\lambda q_k^s\le T$. Then
		\begin{equation}\label{imp-lower-bound-2}
			C_{\lambda}q_k^s\leq T<C_{\lambda}q_{k+1}^s.
		\end{equation}
		The time-averaged $p$th moment is at least $q_k^p\langle P(q_k,\cdot)\rangle(T)$. Using \eqref{imp-lower-bound-1} and \eqref{imp-lower-bound-2}, and taking the subsequence $T=C_\lambda q_k^s$ in the last step, we get
		\begin{align*}
			\tilde{\beta}^+(\alpha,\lambda,\theta,p)&\geq\limsup_{T\to\infty}\frac{\log\left(|q_k|^p\cdot\left\langle P(q_k,\cdot)\right\rangle (T)\right)}{p\log T}\\
			&\geq\limsup_{T\to\infty}\frac{p\log q_k-(2+\frac{2\xi}{s})\log T}{p\log T}\geq\frac{1}{s}-\frac{2}{p}\left(1+\frac{\xi}{s}\right).
		\end{align*}
		Hence
		\begin{align*}
			\mathcal{T}^+_{u}(\alpha,\lambda,\theta)&=\lim_{p\to\infty}\tilde{\beta}^+(\alpha,\lambda,\theta,p)\geq\frac{1}{s}=\left(\limsup_{k\to\infty}\frac{-\log |B^{\max}_k|}{\log q_k}+\rho\right)^{-1}.
		\end{align*}
		Letting $\rho\downarrow0$ proves (1).

		Similarly, using $T<C_\lambda q_{k+1}^s$ in \eqref{imp-lower-bound-2}, we obtain
		\begin{align*}
			\tilde{\beta}^-(\alpha,\lambda,\theta,p)&\geq\liminf_{T\to\infty}\frac{p\log q_k-(2+\frac{2\xi}{s})\log T}{p\log T}\\
			&\geq\frac{1}{s}\cdot\liminf_{k\to\infty}\frac{\log q_k}{\log q_{k+1}}-\frac{2}{p}\left(1+\frac{\xi}{s}\right),
		\end{align*}
		and hence
		\begin{align*}
			\mathcal{T}^-_{u}(\alpha,\lambda,\theta)&=\lim_{p\to\infty}\tilde{\beta}^-(\alpha,\lambda,\theta,p)\geq\liminf_{k\to\infty}\frac{\log q_k}{\log q_{k+1}}\cdot\left(\limsup_{k\to\infty}\frac{-\log |B^{\max}_k|}{\log q_k}+\rho\right)^{-1}.
		\end{align*}
		Letting $\rho\downarrow0$ proves (2).
	\end{proof}

As two applications of Theorem \ref{lower-transport}, we now prove Theorem \ref{main-result-1} and Proposition \ref{main-result-2}.

\begin{proof}[Proof of Theorem \ref{main-result-1}]
		(1) For $\alpha\in\mathbb I$, we have $n^{-1}\log q_n\to\gamma$ and hence $\log q_k/\log q_{k+1}\to1$. By Theorem \ref{lower-bound-transport}(2),
	\begin{align*}
		\mathcal{T}^-_{u}(\alpha,\lambda,\theta)&\geq\liminf_{k\to\infty}\frac{\log q_k}{\log q_{k+1}}\cdot\liminf_{k\to\infty}\frac{\log q_k}{-\log |B^{\max}_k|}\\
		&=\frac{\gamma}{-\liminf_{k\to\infty}\frac{1}{k}\log|B^{\max}_k|}.
	\end{align*}
	Combining this with Proposition \ref{upper-bound-trans}, we obtain
	\begin{equation}\label{lower-upper-1}
		\frac{-\gamma}{\liminf_{k\to\infty}\frac{1}{k}\log|B^{\max}_k|}\leq\mathcal{T}^-_{u}(\alpha,\lambda,\theta)\leq\mathcal{T}^+_{u}(\alpha,\lambda,\theta)\leq\frac{-\gamma}{\limsup_{k\to\infty}\frac{1}{k}\log|B^{\max}_k|}.
	\end{equation}
	By Proposition \ref{limit-longest-band}, for every $\alpha\in\mathbb I$,
	\begin{equation}\label{lower-upper-2}
		\lim_{k\to\infty}\frac{1}{k}\log|B^{\max}_k|=\lim_{s\to\infty}\mathbf{P}'_{\lambda}(s).
	\end{equation}
It follows from \eqref{lower-upper-1} and \eqref{lower-upper-2} that
\begin{equation}\label{lower-upper-3}
\mathcal{T}^-_{u}(\alpha,\lambda,\theta)=\mathcal{T}^+_{u}(\alpha,\lambda,\theta)=-\frac{\gamma}{\lim_{s\to\infty}\mathbf{P}'_{\lambda}(s)}=:\mathcal T(\lambda).
\end{equation}

	(2) The denominator is continuous and strictly negative, hence bounded away from zero on compact intervals. Proposition \ref{limit-longest-band} therefore implies that $\mathcal T$ is Lipschitz continuous on every bounded subinterval of $[24,\infty)$. Intersecting $\mathbb I$ with the full-measure set in \cite[Proposition 6.1]{DGLQ2015}, we have $\lim_{\lambda\to\infty}\lim_{k\to\infty}\log|B_k^{\max}|/(k\log\lambda)=-\log((1+\sqrt5)/2)/\log2$. Hence
	\begin{equation*}
		\lim_{\lambda\to\infty}\mathcal{T}(\lambda)\log\lambda=\frac{\pi^2}{12\log\frac{1+\sqrt{5}}{2}}.
	\end{equation*}

\end{proof}
	\begin{proof}[Proof of Proposition \ref{main-result-2}]
As explained in Remark \ref{remark-2}, we only need to show the second equality in \eqref{3} and the second inequality in \eqref{4}. For the first part, see \eqref{lower-upper-3}; the second part follows directly from the strict convexity of $\p_\lambda$ in Proposition \ref{upper-bound-trans}. 
	\end{proof}

	\section{Proof of Proposition \ref{upper-bound-matrix}}\label{Proof of upper-bound-matrix}

	The proof of the upper bound on the norms of the transfer matrices proceeds in three steps. First, we estimate the matrices $\M_n=\M(q_n;\lambda,\alpha,0,z),\, n\ge1,$ as stated in Lemma \ref{D-estimate}. Next, we use Lemma \ref{MM-MZ-estimate} to interpolate between these scales and obtain bounds for $\M(n;\lambda,\alpha,0,z)$. Finally, we extend the estimates to $\M(n;\lambda,\alpha,\theta,z)$ for arbitrary $\theta$ by partitioning the corresponding words.

Throughout this section, fix $\lambda\ge24$ and an irrational $\alpha=[a_1,a_2,\ldots]$.
For $k\in\N$, choose $w\in\Omega^{\alpha}_k$ with $B_w=B_k^{\max}$ and fix $z\in D_w$.

	\subsection{A preliminary lemma}

	Before proving Lemma \ref{D-estimate}, we state the following bounds.
	\begin{lemma}\label{bounded}
		There exists a constant $C_1=C_1(\lambda)>1$ such that the following statements hold for every $k\in\N$, every $w\in\Omega_k^\alpha$ with $B_w=B_k^{\max}$, and every $z\in D_w$.

		(1) We have $$\sup_{0\leq n\leq k}\{|x_n(z)|,\,|y_n(z)|\}\leq C_1.$$

		(2) We have
		\begin{equation*}
			\sup_{0\leq n\leq k-1}\left\{\frac{|S_{m}(x_n(z))|}{|m|}:|m|=1,2,\cdots,a_{n+1}\right\}\leq C_1,
		\end{equation*}
		where the Chebyshev polynomials $S_k$ are defined by
		\begin{equation*}
			S_{k+1}(z)=zS_k(z)-S_{k-1}(z),\ k\in\Z, \quad\quad\text{with}\quad S_{0}(z)=0,\ S_{1}(z)=1.
		\end{equation*}
	\end{lemma}

	Parts (1) and (2) bound the trace polynomials and the Chebyshev polynomials, respectively. We prove Lemma \ref{bounded} in Section \ref{bounded-lemma}.

	\subsection{Polynomial growth of the transfer matrix \texorpdfstring{$\M(q_n;\lambda,\alpha,0,z)$}{at the convergent scales}}

	We begin by proving Lemma \ref{D-estimate}, which yields a polynomial bound on the growth of $\M_n=\M(q_n;\lambda,\alpha,0,z)$ for $1\le n\le k$.

	For $0\leq n\leq k$, write
	\begin{align*}
		\M_{n}=\M_{n}(z),\, \mathbf{Y}_{n}=\M_{n-1}(z)\M_{n}(z),\, x_n=\mathrm{tr}(\M_n(z)),\ y_n=\mathrm{tr}(\mathbf{Y}_n(z)),
	\end{align*}
	and write $S_{a_{n+1}-p}$ for $S_{a_{n+1}-p}(x_n)$ for $p=0,1,2$.

	The following recursion from \cite[Lemma 2]{IRT1992} is the starting point for the proof of Lemma \ref{D-estimate}.
	\begin{lemma}\label{def-martix-B}
		For each integer $n\geq0$, we have
		\begin{equation*}
			\Big(\mathbf{I},\,\M_{n+1},\,\M_{n},\,\mathbf{Y}_{n+1}\Big)^T
			=\mathbf{B}_n\cdot\Big(\mathbf{I},\,\M_{n},\,\M_{n-1},\, \mathbf{Y}_{n}\Big)^T,
		\end{equation*}
		where $\mathbf{B}_n\in\mathrm{SL}(4,\mathbb C)$ is given by
		\begin{equation*}
			\mathbf{B}_n=\begin{pmatrix}
				1 & 0 & 0 & 0 \\
				0 & 0 & -S_{a_{n+1}-1}& S_{a_{n+1}} \\
				0 & 1 & 0 & 0 \\
				x_{n-1}S_{a_{n+1}-2}-y_nS_{a_{n+1}-1} & x_{n+1} & -S_{a_{n+1}-2} & S_{a_{n+1}-1}
			\end{pmatrix}.
		\end{equation*}
	\end{lemma}
\begin{remark}\label{Chebyshev-matrix}
	(1) By the Cayley--Hamilton theorem, for every $\mathbf{A}\in\mathrm{SL}(2,\mathbb C)$ and $n\ge0$,
	\begin{equation*}
		\mathbf{A}^n=S_{n}(\mathrm{tr}(\mathbf{A}))\mathbf{A}-S_{n-1}(\mathrm{tr}(\mathbf{A}))\mathbf{I}, \quad \mathrm{tr}(\mathbf{A})=\mathrm{tr}(\mathbf{A}^{-1}),
	\end{equation*}
	with the convention $\mathbf A^0=\mathbf I$. Thus the recursion in Lemma \ref{def-martix-B} also holds for complex $z$, since it is a polynomial identity.

	(2) By Lemma \ref{contian-lemma} below, $D_w\subseteq D_{w|_0}$. Since $x_0(z)=z$ and $y_0(z)=z-\lambda$, we have $|z|\le\lambda+2$. It follows from \eqref{M-0-1} that
	$$
	 \|\M_{-1}\|\leq\lambda+2\leq2\lambda,\qquad
	 \|\M_0\|\leq|z|+2\leq2\lambda,\qquad
	 \|\mathbf Y_0\|\leq\|\M_{-1}\|\|\M_{0}\|\leq4\lambda^2.
	$$
\end{remark}

	For nonnegative integers $m,n$, define $\mathbf D(n,m)\in\mathrm{SL}(4,\mathbb C)$ by
	\begin{align*}
		\mathbf{D}(n,0)=\mathbf{I},\qquad
		\mathbf{D}(n,m)=\mathbf{B}_{n+m}\mathbf{D}(n,m-1),\quad\text{if}\quad m\geq1.
	\end{align*}
	Then $\D(n,m)=\mathbf{B}_{n+m}\cdots\mathbf{B}_{n+1}$ for $m\geq1$. By Lemma \ref{def-martix-B},
	\begin{equation}\label{D-matrix}
		\Big(\mathbf{I},\,\M_{n+m+1},\,\M_{n+m},\,\mathbf{Y}_{n+m+1}\Big)^T
		=\mathbf{D}(n,m)\cdot\Big(\mathbf{I},\,\M_{n+1},\,\M_{n},\, \mathbf{Y}_{n+1}\Big)^T.
	\end{equation}

	We denote the entry in row $i$ and column $j$ of $\mathbf{D}(n,m)$ by $\mathbf{D}(n,m)_{ij}$.

	\begin{lemma}\label{D-estimate}
		Let $C_2=32\lambda^2 C_1^2$. For every $k\in\N$, the following statements hold.

		$(1)$ For nonnegative integers $m,n$ with $n+m\leq k-1$, we have $|\mathbf{D}(n,0)_{ij}|\leq1$ and, if $m\geq1$,
		\begin{equation*}
			|\D(n,m)_{ij}|\leq \prod_{p=n+2}^{n+m+1}C_2a_p,\quad\forall\ i,j\in\{1,2,3,4\}.
		\end{equation*}

		$(2)$ For any $1\leq n\leq k$, we have
		\begin{equation*}
			\|\M_n\|,\ \|\mathbf{Y}_n\|\leq\prod_{p=1}^{n}C_2a_p.
		\end{equation*}
	\end{lemma}
	\begin{proof}
		(1) Fix $k\in\N$ and nonnegative integers $m,n$ with $n+m+1\leq k$. The case $m=0$ is immediate, so suppose $m\geq1$.

	By Lemma \ref{bounded}, increasing $C_1$ if necessary to include $|x_{-1}|=2$, we have
		\begin{equation}\label{bounded-x-z}
			\sup_{0\leq p\leq m}\{|x_{n+p-1}|,|x_{n+p+1}|,|y_{n+p}|\}\leq C_1,
		\end{equation}
		and
		\begin{equation}\label{bounded-S}
			\sup_{0\leq p\leq m}\frac{\sup\{|S_{a_{n+p+1}-2}|,\,|S_{a_{n+p+1}-1}|,\,|S_{a_{n+p+1}}|\}}{a_{n+p+1}}\leq C_1.
		\end{equation}
		By the definition of $\mathbf{B}_n$ in Lemma \ref{def-martix-B}, equations \eqref{bounded-x-z} and \eqref{bounded-S} imply
		\begin{equation}\label{bounded-B}
			|(\mathbf{B}_{n+p})_{ij}|\leq 2C^2_1a_{n+p+1},\quad \forall\ 0\leq p\le m\quad\text{and}\quad i,j\in\{1,2,3,4\}.
		\end{equation}
		For any two complex $4\times4$ matrices $A,B$, we have $|(AB)_{ij}|\leq4\max_{p,q}|A_{pq}|\max_{p,q}|B_{pq}|$. Hence
		\begin{equation*}
			|\D(n,m)_{ij}|=|(\mathbf{B}_{n+m}\cdots\mathbf{B}_{n+1})_{ij}|\leq 4^{m-1}\prod_{p=1}^{m}2C_1^2a_{n+p+1}\leq \prod_{p=n+2}^{n+m+1}C_2a_{p},
		\end{equation*}
		where $C_2$ depends only on $\lambda$.

		(2) Let $1\leq n\leq k$. By Lemma \ref{def-martix-B}, \eqref{bounded-B}, and Remark \ref{Chebyshev-matrix}(2),
		\begin{align*}
			\|\M_{n}\|&\leq\sum_{j=1}^{4}|(\mathbf{B}_{n-1}\cdots \mathbf{B}_1\mathbf{B}_0)_{2j}|\cdot\max\left\{1,\|\M_0\|,\|\M_{-1}\|,\|\mathbf{Y}_0\|\right\}\\
			&\leq4^n\Big(\prod_{p=0}^{n-1}2C_1^2a_{p+1}\Big)\cdot 4\lambda^2
			 \leq\prod_{p=1}^{n}C_2a_p.
		\end{align*}

		The same argument applied to the fourth row gives the bound for $\|\mathbf{Y}_n\|$.
	\end{proof}
	\subsection{Polynomial growth of the transfer matrix \texorpdfstring{$\M(n;\lambda,\alpha,0,z)$}{at phase zero}}

	We now turn to the second step and interpolate the estimates of the previous lemma to lengths other than the denominators $q_n$.

	The following lemma is analogous to \cite[Lemmas 7 and 8]{IRT1992}. We give the details to show how the dependence on the continued fraction coefficients leads to a polynomial bound in the length.
	\begin{lemma}\label{MM-MZ-estimate}
		Let $m\geq2$ and $C_3=12C_1^2C_2=384\lambda^2 C_1^4$. For every $k\in\N$, the following statements hold.

		$(1)$ For any strictly increasing sequence of nonnegative integers $n_1<\cdots<n_m\leq k$, we have
		\begin{align*}
			\|\M_{n_1}\cdots\M_{n_{m-1}}\M_{n_m}\|,\ \|\M_{n_1}\cdots\M_{n_{m-1}}\mathbf{Y}_{n_m}\|\leq\prod_{p=1}^{n_m}C_3a_{p}.
		\end{align*}

		$(2)$ For the same indices and any nonnegative integers $\varepsilon_1,\ldots,\varepsilon_m$ satisfying
		\begin{equation}\label{def-varepsilon}
			\varepsilon_i\leq\begin{cases}
				a_{n_i+1},\quad&\text{if } n_i<k,\\
				1,\quad&\text{if }n_i=k,
			\end{cases}
		\end{equation}
		we have
		\begin{equation*}
			\|\M_{n_1}^{\varepsilon_{1}}\cdots\M_{n_{m}}^{\varepsilon_{m}}\|
			 \leq 2C_1\max\{1,\varepsilon_m\}\prod_{p=1}^{n_m}C_3a^2_{p}.
		\end{equation*}
	\end{lemma}
	\begin{proof}
		(1) We prove the slightly sharper bound $(6C_1)^{m-1}\prod_{p=1}^{n_m}C_2a_p$ by induction on $m$. Since $m-1\le n_m$, this implies (1).
		For $m=2$, \eqref{D-matrix} and Remark \ref{Chebyshev-matrix}(1) give
		\begin{align}
			\M_{n_1}\M_{n_2}
			 &=\M_{n_1}\big[D_{21}\mathbf I+D_{22}\M_{n_1+1}+D_{23}\M_{n_1}+D_{24}\mathbf Y_{n_1+1}\big]\notag\\
			 &=D_{21}\M_{n_1}+D_{22}\mathbf Y_{n_1+1}+D_{23}(x_{n_1}\M_{n_1}-\mathbf I)+D_{24}(x_{n_1}\mathbf Y_{n_1+1}-\M_{n_1+1})\notag\\
			 &=-D_{23}\mathbf I-D_{24}\M_{n_1+1}+[D_{21}+x_{n_1}D_{23}]\M_{n_1}+[D_{22}+x_{n_1}D_{24}]\mathbf Y_{n_1+1}\label{M-n-k-expanding}
		\end{align}

		and
		\begin{align*}
			\M_{n_1}\mathbf{Y}_{n_2}&=-D_{43}\mathbf I-D_{44}\M_{n_1+1}+[D_{41}+x_{n_1}D_{43}]\M_{n_1}+[D_{42}+x_{n_1}D_{44}]\mathbf Y_{n_1+1},
		\end{align*}
		where $D_{ij}=\D(n_1,n_{2}-n_{1}-1)_{ij}$.
		Combining Lemmas \ref{bounded} and \ref{D-estimate} with Remark \ref{Chebyshev-matrix}(2) when $n_1=0$, we obtain
		\begin{align}
			\|\M_{n_1}\M_{n_2}\|&\leq\max\limits_{1\leq j\leq4}|D_{2j}|\Big(1+\|\M_{n_1+1}\|+(1+C_1)\|\M_{n_1}\|+(1+C_1)\|\mathbf{Y}_{n_1+1}\|\Big)\notag\\
			&\leq\max\limits_{1\leq j\leq4}|D_{2j}|\cdot6C_1\cdot\max\{1,\|\M_{n_1}\|,\|\M_{n_1+1}\|,\|\mathbf{Y}_{n_1+1}\|\}\label{M-n-k-estimate}\\
			&\leq\begin{cases}
		1\cdot 6C_1\cdot\Big(\prod_{p=1}^{n_1+1}C_2a_p\Big)\ \ &\text{if}\ n_2=n_1+1,\\
		\Big(\prod_{p=n_1+2}^{n_2}C_2a_p\Big)\cdot6C_1\cdot \Big(\prod_{p=1}^{n_1+1}C_2a_p\Big)\ &\text{if}\ n_2>n_1+1
			\end{cases}\notag\\
		&\leq6C_1\prod_{p=1}^{n_2}C_2a_p,\notag
		\end{align}
and similarly $\|\M_{n_1}\mathbf{Y}_{n_2}\|\leq6C_1\prod_{p=1}^{n_2}C_2a_p$.

		Assume that the sharper bound holds for products of $2,\ldots,m-1$ factors. Write $U=\M_{n_1}\cdots\M_{n_{m-2}}$. Expanding $\M_{n_{m-1}}\M_{n_m}$ as in \eqref{M-n-k-expanding}, we obtain
		\begin{align*}
			\|U\M_{n_{m-1}}\M_{n_m}\|
			 &\leq|\tilde D_{23}|\,\|U\|+|\tilde D_{24}|\,\|U\M_{n_{m-1}+1}\|\\
			 &\quad+|\tilde D_{21}+x_{n_{m-1}}\tilde D_{23}|\,\|U\M_{n_{m-1}}\|+|\tilde D_{22}+x_{n_{m-1}}\tilde D_{24}|\,\|U\mathbf Y_{n_{m-1}+1}\|,
		\end{align*}
		where $\tilde D_{ij}=\D(n_{m-1},n_m-n_{m-1}-1)_{ij}$. By the induction hypothesis, each norm on the right is at most $(6C_1)^{m-2}\prod_{p=1}^{n_{m-1}+1}C_2a_p$. For a single factor we use Lemma \ref{D-estimate}(2) or Remark \ref{Chebyshev-matrix}(2). As in \eqref{M-n-k-estimate}, the sum of the absolute values of the coefficients is at most $6C_1\prod_{p=n_{m-1}+2}^{n_m}C_2a_p$, with the empty product equal to one. The same argument with row four in place of row two gives
		\begin{align*}
			\|\M_{n_1}\cdots\M_{n_m}\|,\quad
			 \|\M_{n_1}\cdots\M_{n_{m-1}}\mathbf Y_{n_m}\|
			 \leq (6C_1)^{m-1}\prod_{p=1}^{n_m}C_2a_p
			 \leq\prod_{p=1}^{n_m}6C_1C_2a_p .
		\end{align*}

		(2) Expanding each power by Remark \ref{Chebyshev-matrix}(1) and applying the triangle inequality, we obtain
		\begin{align}
			&\|\M_{n_1}^{\varepsilon_{1}}\cdots\M_{n_{m-1}}^{\varepsilon_{m-1}}\M_{n_m}^{\varepsilon_{m}}\|\notag\\
			=&\left\|\Big(S_{\varepsilon_{1}}(x_{n_1})\M_{n_1}-S_{\varepsilon_{1}-1}(x_{n_1})\mathbf{I}\Big)\cdots \Big(S_{\varepsilon_{m}}(x_{n_m})\M_{n_m}-S_{\varepsilon_{m}-1}(x_{n_m})\mathbf{I}\Big)\right\|\notag\\
			\leq&\Big(\prod_{i=1}^{m}|S_{\varepsilon_{i}}(x_{n_i})|\Big)\cdot\|\M_{n_1}\cdots\M_{n_m}\|+\cdots+\Big(\prod_{i=1}^{m}|S_{\varepsilon_{i}-1}(x_{n_i})|\Big)\cdot\|\mathbf{I}\|.\label{expan}
		\end{align}
		Each of the $2^m$ terms in \eqref{expan} is a scalar coefficient times one of the norms in the set
		\begin{equation*}
			\{\|\mathbf{I}\|,\|\M_{n_1}\|,\cdots,\|\M_{n_m}\|,\|\M_{n_1}\M_{n_2}\|,\cdots,\|\M_{n_1}\M_{n_m}\|,\cdots,\|\M_{n_1}\cdots\M_{n_m}\|\}.
		\end{equation*}
		By Lemma \ref{bounded} and \eqref{def-varepsilon}, using $S_{-1}=-1$, we have
		\begin{equation*}
		 |S_{\varepsilon_i}(x_{n_i})|,\ |S_{\varepsilon_i-1}(x_{n_i})|\leq\begin{cases}
				C_1a_{n_i+1},\quad&\text{if}\ 1\leq i<m,\\
				C_1\max\{1,\varepsilon_m\},\quad&\text{if }i=m.
			\end{cases}
		\end{equation*}
		The indices $n_i+1$ for $i<m$ are distinct and at most $n_m$. Thus the coefficient of each norm in \eqref{expan} is bounded by
		$$
		 C_1\max\{1,\varepsilon_m\}\prod_{i=1}^{m-1} C_1a_{n_i+1}
		 \leq C_1\max\{1,\varepsilon_m\}\prod_{p=1}^{n_m} C_1a_p .
		$$
		The estimate just proved in (1) bounds each norm by $\prod_{p=1}^{n_m}6C_1 C_2a_p$, including the identity and single factors by Remark \ref{Chebyshev-matrix}(2) and Lemma \ref{D-estimate}. Since $m\le n_m+1$, we obtain
		\begin{equation*}
			\|\M_{n_1}^{\varepsilon_1}\cdots\M_{n_m}^{\varepsilon_m}\|
			 \leq 2C_1\max\{1,\varepsilon_m\}\prod_{p=1}^{n_m}12C_1^2C_2a_p^2.
		\end{equation*}
		This proves (2).
	\end{proof}
	\begin{lemma}\label{upper-bound-matrix-0}
		Let $\lambda\ge24$. With $C=2C_1 C_3$ and $\xi=2+3\log C_3$, we have, for every irrational $\alpha\in(0,1)$, every $k\in\N$, every $w\in\Omega_k^\alpha$ with $B_w=B_k^{\max}$, and every $z\in D_w$,
		$$\|\M(n;\lambda,\alpha,0,z)\|\leq Cn^{\xi},\quad 1\leq n\leq q_k.$$
	\end{lemma}
	\begin{proof}
		The case $n=1$ follows from the one-step bound. For $n>1$, choose $0\leq m\leq k-1$ so that $q_m<n\leq q_{m+1}$. If $n<q_{m+1}$, the greedy Ostrowski expansion \cite{Os1922} is
		$$n=\sum_{i=0}^{m}\varepsilon_iq_i,$$
		where $\varepsilon_m=\lfloor n/q_m\rfloor\le a_{m+1}$ and, for $0\le i<m$,
		\begin{align*}
			\varepsilon_i=\left\lfloor\frac{n-\sum_{j=i+1}^{m}\varepsilon_jq_j}{q_i}\right\rfloor\in\{0,1,\ldots,a_{i+1}\}.
		\end{align*}

	We distinguish two cases.

		\textup{Case 1.} Suppose $n=q_{m+1}$. By \eqref{q-n}, $n\geq a_1\cdots a_{m+1}$ and $n\geq 2^{m/2}$. Since $m\leq2\log n/\log2\leq3\log n$, Lemma \ref{D-estimate}(2) yields
		\begin{equation*}
			\|\M(n;\lambda,\alpha,0,z)\|=\|\M_{m+1}\|\leq\prod_{p=1}^{m+1}C_2a_p\leq C_2^{m+1}\cdot n\leq Cn^{\xi}.
		\end{equation*}

		\textup{Case 2.} Suppose $q_m<n<q_{m+1}$. By the standard word recursion recalled below \cite{BIST1989,DL1999}, the prefix of length $n$ consists of $\varepsilon_m$ copies of the standard word of length $q_m$, followed by a shorter prefix. Repeating this decomposition and using the reverse order of multiplication gives(see also \cite[Theorem 9(i)]{IRT1992})
		$$\M(n;\lambda,\alpha,0,z)=\M_0^{\varepsilon_0}\cdots\M_{m}^{\varepsilon_m}.$$

		If $m=0$, then $n=\varepsilon_0<a_1$. By Remark \ref{Chebyshev-matrix} and Lemma \ref{bounded},
		$$
		 \|\M_0^{\varepsilon_0}\|
		 \le |S_{\varepsilon_0}(x_0)|\,\|\M_0\|+|S_{\varepsilon_0-1}(x_0)|
		 \le (2\lambda+1)C_1 n\le Cn^\xi.
		$$

		If $m\ge1$, then $\varepsilon_i\le a_{i+1}$ for $0\le i\le m-1$ and $1\le\varepsilon_m\le n/q_m$. By Lemma \ref{MM-MZ-estimate}(2),
		\begin{align*}
		 \|\M(n;\lambda,\alpha,0,z)\|&=\|\M_0^{\varepsilon_0}\cdots\M_m^{\varepsilon_m}\|
		 \le 2C_1\varepsilon_m\prod_{p=1}^{m}C_3a_p^2\leq2C_1 C_3^m\varepsilon_m q_m^2\le 2C_1 C_3^m n^2 .
		\end{align*}
		Since $n\ge q_m\ge2^{(m-1)/2}$, we have $m\le 2\log n/\log2+1\le3\log n+1$. Thus
		\begin{equation*}
			\|\M(n;\lambda,\alpha,0,z)\|\le 2C_1 C_3^{3\log n+1}n^2=Cn^\xi.
		\end{equation*}
This completes the proof.
	\end{proof}
	\subsection{Proof of Proposition \ref{upper-bound-matrix}}

	In the third step, we extend the estimate to arbitrary phases.
	\begin{proof}[Proof of Proposition \ref{upper-bound-matrix}]

		It suffices to consider $1\le n\le q_k$ and $\theta\in\mathbb T$. Indeed, writing $v_{\alpha,\theta}(j)=\chi_{[1-\alpha,1)}(j\alpha+\theta\pmod 1)$, we have, for $-q_k\le n\le-1$,
		$$v_{\alpha,\theta}(-j)=v_{\alpha,\theta-(|n|+1)\alpha}(|n|-j+1),\qquad 1\le j\le |n|.$$
		Consequently,
		\begin{align*}
			\|\M(n;\lambda,\alpha,\theta,z)\|&=\|\M^{-1}(n;\lambda,\alpha,\theta,z)\|=\|T(-1;\lambda,\alpha,\theta,z)\cdots T(n;\lambda,\alpha,\theta,z)\|\\
			&=\|T(|n|;\lambda,\alpha,\theta',z)\cdots T(1;\lambda,\alpha,\theta',z)\|=\|\M(|n|;\lambda,\alpha,\theta',z)\|,
		\end{align*}
		where $\theta'=\theta-(|n|+1)\alpha\pmod 1$.

		We now prove \eqref{upper-bound-matrix-fourmula} for $1\le n\le q_k$. The case $\theta=0$ follows from Lemma \ref{upper-bound-matrix-0}. For arbitrary $\theta$, we use the word decomposition of \cite{DL1999}.

		We recall some notation from \cite{DL1999}. For $\lambda>0$, $E\in\mathbb C$, and $a\in\{0,1\}$, write
		\begin{equation*}
			T(\lambda,E,a)=\begin{pmatrix}
				E-\lambda a&-1\\
				1&0
			\end{pmatrix}.
		\end{equation*}
		For a word $v=v_1\cdots v_n\in\{0,1\}^*$, we define
		\begin{equation*}
			M(\lambda,E,v)=T(\lambda,E,v_n)\cdots T(\lambda,E,v_1).
		\end{equation*}
		For $n\in\N$, let $v_{\alpha,\theta}^n=v_{\alpha,\theta}(1)\cdots v_{\alpha,\theta}(n)$. Then
		\begin{equation}\label{connect}
			M(\lambda,E,v_{\alpha,\theta}^n)=\M(n;\lambda,\alpha,\theta,E).
		\end{equation}
		Next, define the standard words inductively by
		\begin{equation*}
			s_{-1}=1,\quad s_0=0,\quad s_1=s_0^{a_1-1}s_{-1},\quad s_n=s_{n-1}^{a_n}s_{n-2}\quad(n\ge 2).
		\end{equation*}
		By construction, there is a unique infinite word $u$ such that $s_n$ is a prefix of $u$ for every $n\ge1$. By \cite[Propositions 2.2 and 2.3]{DL1999}, the restriction of $v_{\alpha,0}$ to $\N$ coincides with $u$ and $\mathrm{Sub}(u)=\mathrm{Sub}(v_{\alpha,\theta})$ for every $\theta$, where $\mathrm{Sub}(v)$ denotes the set of finite subwords of $v$. In view of \eqref{connect}, it therefore suffices to prove
		\begin{equation*}
			\|M(\lambda,z,v)\|\leq C|v|^\xi,\qquad v\in\mathrm{Sub}(u),\quad 1\le |v|\le q_k.
		\end{equation*}


		As in \cite[Lemma 3.2 and the proof of Lemma 5.2]{DL1999}, we can write
		$$v=xby,$$
		where $|b|\le2$ and both $x^R$ (the reversal of $x$) and $y$ are prefixes of $u$. Indeed, the decomposition gives $v=sy$ with $s$ a suffix of a standard word. If $|s|>2$, write $s=xb$ with $|b|=2$. Removing these letters from the standard word leaves a palindromic prefix of $u$ \cite[Proposition 2.1]{DL1999} (for $s_1$ this is a string of zeros). The word $x$ is a suffix of this palindrome. Thus $x^R$ is a prefix of $u$. If $|s|\le2$, take $b=s$ and let $x$ be empty. Empty products are interpreted as the identity. Hence
		\begin{equation*}
			\|M(\lambda,z,v)\|\leq\|M(\lambda,z,x)\|\cdot\|M(\lambda,z,b)\|\cdot\|M(\lambda,z,y)\|.
		\end{equation*}

		The reversal identity in \cite[Lemma 5.1]{DL1999} also holds for complex energies. Indeed, $T(\lambda,z,a)^T=J_0T(\lambda,z,a)J_0$ with $J_0=\mathrm{diag}(1,-1)$, and transposition preserves the operator norm. Thus
		\begin{equation*}
			\|M(\lambda,z,x^R)\|=\|M(\lambda,z,x)\|.
		\end{equation*}
		Let $C_0,\xi_0'$ denote the constants in Lemma \ref{upper-bound-matrix-0}. Since $|x|,|y|\leq|v|\leq q_k$, \eqref{connect} and that lemma give
		\begin{equation*}
			\|M(\lambda,z,x^R)\|\leq C_0|v|^{\xi_0'},\qquad \|M(\lambda,z,y)\|\leq C_0|v|^{\xi_0'}.
		\end{equation*}
		Since $|z|\leq\lambda+2$ by Remark \ref{Chebyshev-matrix}(2), each one-step matrix has norm at most $|z|+\lambda+1\leq3\lambda$. Thus $\|M(\lambda,z,b)\|\leq9\lambda^2$.
		Combining the estimates proves the result with $C=9\lambda^2 C_0^2$ and $\xi=2\xi_0'$.
	\end{proof}

	%
	\section{Proof of Lemma \ref{bounded}}\label{bounded-lemma}

	Fix $\lambda\ge24$, $k\in\N$, and $w\in\Omega^\alpha_k$ with $B_w=B_k^{\max}$. We first show that $D_w$ is contained in the complex component associated with each prefix of $w$. For large $a_{m+1}$, this gives the bound $|x_m(z)|\le2$ throughout $D_w$.

	\subsection{The structural lemma}

	For $0\le m\le k$, let $B_m:=B_{w|_m}$ be the spectral generating band of order $m$ containing $B_w$, and let $h_m:=h_{w|_m}$ be its generating polynomial. Denote by $D_m$ the connected component of $\{z\in\mathbb C:|h_m(z)|\le2\}$ containing $B_m$. By Lemma \ref{l.components}(1), $D_m$ contains a unique zero $z_m$ of $h_m$. In particular, $z_k=z_w$.

	We now state the structural lemma.
	\begin{lemma}\label{contian-lemma}
		For every $0\le m\le k$, we have
		\begin{equation}\label{component-nesting}
		    D_k\subseteq D_m.
		\end{equation}
		There exists a constant $C_2=(\lambda\xi_1\xi_2)^8$ such that, whenever $0\le m<k$ and $a_{m+1}\ge C_2$,
		\begin{equation}\label{large-digit-trace}
		    |x_m(z)|\le2 \qquad \forall\,z\in D_k.
		\end{equation}
	\end{lemma}
	The proof uses the following lemma, which we establish in Section \ref{structural-lemma}.
	\begin{lemma}\label{no-2}
		There exists a constant $C_2=(\lambda\xi_1\xi_2)^8$ such that for $1\le m\le k$, if $a_m\geq C_2$, then $\mathbf t(w_m)\ne\mathbf2$.
		Consequently, if $0\le m\le k-1$ and $a_{m+1}\geq C_2$, then $h_m=x_m$.
	\end{lemma}
	\begin{proof}[Proof of Lemma \ref{contian-lemma}]
		For $j\ge0$, set $\mathcal U_j:=\bigcup_{v\in\Omega^\alpha_j}D_v$. By Lemma \ref{l.components}(2), we see that
		$$
		    \mathcal U_{j+1}\subseteq\sigma_j\cup\sigma_{j+1}\subseteq\mathcal U_j.
		$$
		We first show that the sets $D_v$ of a fixed order $m$ are pairwise disjoint. Let $u,v\in\Omega_m^\alpha$ be distinct. If $h_u=h_v$, then $B_u$ and $B_v$ contain distinct zeros of this polynomial, since the real bands of order $m$ are disjoint. Thus $D_u$ and $D_v$ are distinct components by Lemma \ref{l.components}(1).

		Otherwise, interchanging $u$ and $v$ if necessary, we may assume that $h_u=y_m$ and $h_v=x_m$. By Lemma \ref{l.components}(2),
		$$
		    D_u=(D_u\cap\sigma_{m-1})\cup(D_u\cap\sigma_m).
		$$
		These two closed sets are disjoint. Indeed, at a point of their intersection, $|x_{m-1}|$, $|x_m|$, and $|y_m|$ would all be at most $2$. The trace invariant \eqref{invarint} would then give $\lambda^2+4\le 3\cdot 2^2+2^3=20$, a contradiction. Since $B_u$ is of type $\mathbf{1}$, Definition \ref{def-band} gives $B_u\subseteq\sigma_{m-1}$. The connectedness of $D_u$ now implies $D_u\cap\sigma_m=\varnothing$. As $D_v\subseteq\sigma_m$, this proves disjointness.

		Thus $\mathcal U_m$ is a finite union of pairwise disjoint compact sets. For $m\le k$, the connected set $D_k$ lies in $\mathcal U_k\subseteq\mathcal U_m$ and intersects $D_m$ because $B_k\subseteq B_m$. This proves \eqref{component-nesting}.

	If $m<k$ and $a_{m+1}\ge C_2$, then $h_m=x_m$ by Lemma \ref{no-2}. Hence $|x_m(z)|=|h_m(z)|\le2$ for every $z\in D_m$. By \eqref{component-nesting}, we see that $D_{k}\subset D_m$ and \eqref{large-digit-trace} holds.
	\end{proof}

	\subsection{Proof of Lemma \ref{bounded}}

	\begin{proof}[Proof of Lemma \ref{bounded}(1)]
		Fix $z\in D_w$. Then $|h_w(z)|\le2$.
		Hence
		$$|x_k(z)|\leq2\quad\text{or}\quad |y_{k}(z)|\leq2.$$
		Recall that the invariant relation: for $n\ge0$ and $z\in\mathbb C$,
		\begin{equation}\label{invariant}
			x_{n}^2(z)+x_{n-1}^2(z)+y_{n}^2(z)-x_{n}(z)x_{n-1}(z)y_{n}(z)=\lambda^2+4.
		\end{equation}

		We distinguish two cases.

		\textup{Case 1.} Suppose $|x_k(z)|\leq2$. We use the trace bound of \cite[Lemma 4.4(c)]{DGLQ2015} with $\delta=0$. To see that $3\lambda$ suffices here, note that $z\in D_n$ for every $n\le k$ by \eqref{component-nesting}. If $|x_n(z)|>2$, then $|y_n(z)|\le2$ and $|x_{n-1}(z)|\le2$ by Lemma \ref{l.components}(2). Thus \eqref{invariant} gives $|x_n|^2\le4|x_n|+\lambda^2+12$. In particular,
		\begin{equation*}
			|x_n(z)|\leq 3\lambda,\quad\text{for all}\quad n\in\{0,1,\cdots,k\}.
		\end{equation*}
		Taking absolute values in \eqref{invariant} after isolating $y_n^2$ yields $|y_n|^2-9\lambda^2|y_n|\leq19\lambda^2+4$ for $0\leq n\leq k$. Consequently,
		\begin{equation*}
			|y_n(z)|\leq\frac{9\lambda^2+\sqrt{81\lambda^4+76\lambda^2+16}}{2}\leq10\lambda^2,\qquad 0\leq n\leq k.
		\end{equation*}

		\textup{Case 2.} Suppose $|x_k(z)|>2$ and $|y_k(z)|\leq2$. Since $z\in D_w$ and $z\notin\sigma_k$, Lemma \ref{l.components}(2) gives $|x_{k-1}(z)|\leq2$. Applying Case 1 up to $k-1$ gives $\max\{|x_n(z)|,|y_n(z)|\}\leq10\lambda^2$ for $0\leq n\leq k-1$. Applying \eqref{invariant} once more yields $|x_k|^2-4|x_k|\leq\lambda^2+12$, so $|x_k|\leq 3\lambda$. In both cases,
		\begin{equation}\label{bounded-x-y}
\sup_{0\leq n\leq k}\{|x_n(z)|,\,|y_n(z)|\}\leq24\lambda^2\leq\lambda^3.
		\end{equation}
 This proves (1).
	\end{proof}

	\begin{proof}[Proof of Lemma \ref{bounded}(2)]
		Fix $z\in D_w$ and $0\le n<k$. Choose a root $\omega$ of $\omega^2-x_n(z)\omega+1=0$ with $|\omega|\ge1$. Since $x_n(z)=\omega+\omega^{-1}$, the recurrence for $S_m$ gives, for $m\ge1$,
		$$
		    S_m(x_n(z))=\sum_{j=1}^m\omega^{m+1-2j},
		    \qquad
		    (\omega-\omega^{-1})\cdot S_m(x_n(z))=\omega^m-\omega^{-m}.
		$$
		Both identities remain valid for $\omega=\pm1$. Since $S_{-m}=-S_m$, we obtain
		$$
		    |S_m(x_n(z))|\le |m|\,|\omega|^{|m|-1},\qquad 1\le |m|\le a_{n+1}.
		$$

	We distinguish two cases.
	
		\textup{Case 1.} Suppose $a_{n+1}<C_2$. By \eqref{bounded-x-y},
		$|\omega|\le |x_n(z)|+|\omega|^{-1}\le 1+\lambda^3$. Thus
		$$
		    |S_m(x_n(z))|\le |m|(1+\lambda^3)^{C_2},\qquad 1\le |m|\le a_{n+1}.
		$$

		\textup{Case 2.} Suppose $a_{n+1}\ge C_2$. By \eqref{large-digit-trace} in Lemma \ref{contian-lemma}, $|x_{n}(z)|\le2$. We bound $|\omega|^{a_{n+1}}$ directly using two consecutive traces. Write $a=a_{n+1},\,x_n=x_n(z)$ and $y_n=y_n(z)$. By the recursion $\M_{n+1}=\M_{n-1}\M_n^a$, cyclicity of the trace, and Remark \ref{Chebyshev-matrix}(1),
		\begin{align*}
		    x_{n+1}&=y_nS_a(x_n)-x_{n-1}S_{a-1}(x_n),\\
		    y_{n+1}&=y_nS_{a+1}(x_n)-x_{n-1}S_a(x_n)
		             =(x_nx_{n-1}-x_{n-1})S_a(x_n)-y_nS_{a-1}(x_n).
		\end{align*}
		Multiplying the first identity by $y_n$ and the second by $x_{n-1}$, then subtracting and using \eqref{invariant}, gives
		$$
		    y_nx_{n+1}-x_{n-1}y_{n+1}
		    =(y_n^2+x_{n-1}^2-x_nx_{n-1}y_n)S_a(x_n)
		    =(\lambda^2+4-x_n^2)S_a(x_n).
		$$
		Since $|\lambda^2+4-x^2|\ge\lambda^2$, it follows from \eqref{bounded-x-y} and $x_{-1}=2$ that
		$$
		    |S_{a_{n+1}}(x_n(z))|=|S_a(x_n(z))|
		    =\left|\frac{y_n(z)x_{n+1}(z)-x_{n-1}(z)y_{n+1}(z)}
		                     {\lambda^2+4-x_n(z)^2}\right|
		    \le 2\lambda^4.
		$$
		Using $(\omega-\omega^{-1})^2=x_n(z)^2-4$ and $|x_n(z)|\leq2$, we conclude that
		$$
		    |\omega|^{a_{n+1}}
		    \le |\omega|^{-a_{n+1}}+|\omega-\omega^{-1}|\,|S_{a_{n+1}}(x_n)|
		    \le 1+2\lambda^4\sqrt{|x_n(z)^2-4|}\leq\lambda^5.
		$$
		The finite sum above now gives
		$$
		    |S_m(x_n(z))|\leq|m||\omega|^{|m|-1}\leq|m||w|^{a_{n+1}}\le \lambda^5|m|,
		    \qquad 1\le |m|\le a_{n+1}.
		$$
		Taking $C_1=(1+\lambda^3)^{C_2}$ proves the lemma.
	\end{proof}
	\subsection{Proof of Lemma \ref{no-2}}\label{structural-lemma}

	Recall that $w\in\Omega^\alpha_k$ satisfies $B_w=B_k^{\max}$. We prove Lemma \ref{no-2} by contradiction. In view of Remark \ref{remark-compare}, if $a_m$ is sufficiently large and $\mathbf t(w_m)=\mathbf2$ for some $1\le m\le k$, we will construct $\hat w\in\Omega^\alpha_k$ such that $|B_{\hat w}|>|B_w|$.

	Write $w=uv$, where $u\in\Omega^\alpha_{m-1}$ and $v_1=(\mathbf2,1)_{a_m}$. To construct $\hat w$, we modify only the last few symbols of $u$ and the first few symbols of $v$. We denote the corresponding replacement maps by $f$ and $g$, respectively.
	\subsubsection{The tail-replacement map \texorpdfstring{$f$}{f}}

	Since $v_1=(\mathbf2,1)_{a_m}$, we have $\mathbf t(u)=\mathbf1$. For words $u\in\Omega^\alpha_{m-1}$ of this type, we define $f(u)\in\Omega^\alpha_{m-1}$ in the following four cases.

	\textup{Case 1.} If $m=1$, define
	\begin{equation}\label{f-1}
		f(u):=\mathbf{3},\quad \text{since}\ u=\mathbf{1}.
	\end{equation}

	\textup{Case 2.} If $m=2$ and $a_{m-1}=1$, define
	\begin{equation}\label{f-2}
		f(u):=
		\mathbf{1}(\mathbf{2},1)_{1}\quad \text{since}\ u=\mathbf{3}(\mathbf{1},1)_{1}.
	\end{equation}

	\textup{Case 3.} If $m>2$ and $a_{m-1}=1$, define
	\begin{equation}\label{f-3}
		f(u):=\begin{cases}
			\tilde{u}(\mathbf{2},1)_{a_{m-2}}(\mathbf{3},1)_{1},\quad&\text{if}\ u=\tilde{u}(\mathbf{2},1)_{a_{m-2}}(\mathbf{1},i)_{1},\\
			\tilde{u}(\mathbf{1},j)_{a_{m-2}}(\mathbf{2},1)_{1},\quad&\text{if}\ u=\tilde{u}(\mathbf{3},j)_{a_{m-2}}(\mathbf{1},1)_{1}.
		\end{cases}
	\end{equation}

	\textup{Case 4.} If $m\geq2$ and $a_{m-1}>1$, define
	\begin{equation}\label{f-4}
		f(u):=\begin{cases}
			\hat{u}(\mathbf{3},1)_{a_{m-1}},\quad&\text{if}\ u=\hat{u}(\mathbf{1},1)_{a_{m-1}},\\
			\hat{u}(\mathbf{3},j-1)_{a_{m-1}},\quad&\text{if}\ u=\hat{u}(\mathbf{1},j)_{a_{m-1}},j>1.
		\end{cases}
	\end{equation}

	The admissibility rules show that $f$ is well defined. Moreover, $u$ and $f(u)$ can differ only in their last two positions.
	\begin{remark}\label{remark-f}
		For every $u$ of type $\mathbf1$, we have $f(u)\in\Omega^\alpha_{m-1}$ and $\mathbf t(f(u))\in\{\mathbf2,\mathbf3\}$.
	\end{remark}

	Lemma \ref{compare-polynomial} gives the following estimate.
	\begin{lemma}\label{estimate-f}
		With $u$ and $f$ as above, we have
		\begin{equation*}
			\frac{|B_{u}|}{|B_{f(u)}|}\leq\lambda^2\xi_1^4.
		\end{equation*}
	\end{lemma}
	\begin{proof}
		We consider the four cases in the definition of $f$.

		\textup{Case 1.} Suppose $f$ is given by \eqref{f-1}. Since $B_{\mathbf1}=[\lambda-2,\lambda+2]$ and $B_{\mathbf3}=[-2,2]$, we have
		$$\frac{|B_u|}{|B_{f(u)}|}=\frac{|B_{\mathbf{1}}|}{|B_{\mathbf{3}}|}=1.$$

		\textup{Case 2.} Suppose $f$ is given by \eqref{f-2}. The type-$\mathbf2$ child coincides with its parent when the digit is one, since the two generating polynomials agree. Hence
		$$
		 \frac{|B_u|}{|B_{f(u)}|}=
		 \frac{|B_{\mathbf3(\mathbf1,1)_1}|}{|B_{\mathbf1(\mathbf2,1)_1}|}
		 \leq\frac{|B_{\mathbf3}|}{|B_{\mathbf1}|}=1 .
		$$

		\textup{Case 3.} Suppose $f$ is given by \eqref{f-3}. If $u=\tilde{u}(\mathbf{2},1)_{a_{m-2}}(\mathbf{1},i)_{1}$, then Lemma \ref{compare-polynomial} gives
		\begin{align*}
			\frac{|B_{u}|}{|B_{f(u)}|}=\frac{|B_{\tilde{u}(\mathbf{2},1)_{a_{m-2}}(\mathbf{1},i)_1}|}{|B_{\tilde{u}(\mathbf{2},1)_{a_{m-2}}(\mathbf{3},1)_1}|}\leq\xi_1^2\cdot\frac{\sin^2\frac{i\pi}{3}}{\sin^2\frac{\pi}{3}}=\xi_1^2.
		\end{align*}
		If $u=\tilde{u}(\mathbf{3},j)_{a_{m-2}}(\mathbf{1},1)_{1}$, the same lemma and the equality of the parent and child in the last step of $f(u)$ give
		\begin{align*}
			\frac{|B_u|}{|B_{f(u)}|}
			 &\leq\frac{|B_{\tilde{u}(\mathbf3,j)_{a_{m-2}}}|}
			 {|B_{\tilde{u}(\mathbf1,j)_{a_{m-2}}}|}
			 \leq \xi_1^2 .
		\end{align*}

		\textup{Case 4.} Suppose $f$ is given by \eqref{f-4}. If $u=\hat{u}(\mathbf{1},1)_{a_{m-1}}$, then Lemma \ref{compare-polynomial} gives
		$$
		\frac{|B_{u}|}{|B_{f(u)}|}=\frac{|B_{\hat{u}(\mathbf{1},1)_{a_{m-1}}}|}{|B_{\hat{u}(\mathbf{3},1)_{a_{m-1}}}|}\leq \xi_1^2.$$
		If $u=\hat{u}(\mathbf{1},j)_{a_{m-1}}$ with $j>1$, we have
		$$
		\frac{|B_{u}|}{|B_{f(u)}|}=\frac{|B_{\hat{u}(\mathbf{1},j)_{a_{m-1}}}|}{|B_{\hat{u}(\mathbf{3},j-1)_{a_{m-1}}}|}\leq \xi^2_1\cdot\frac{\sin^2\frac{j\pi}{a_{m-1}+2}}{\sin^2\frac{(j-1)\pi}{a_{m-1}+2}}\leq \xi^2_1\cdot4.$$
		The last inequality follows from $\sin(jt)\le2\sin((j-1)t)$ for $t=\pi/(a_{m-1}+2)$ and $2\le j\le a_{m-1}+1$. Indeed, $\sin t\le\sin((j-1)t)$, so the addition formula gives the desired bound. This completes the proof.
	\end{proof}

	\subsubsection{The head-replacement map \texorpdfstring{$g$}{g}}

	For an admissible suffix $v=v_1\cdots v_{k-m+1}$ beginning with $v_1=(\mathbf2,1)_{a_m}$, assume $a_m>1$. We define $g(v)$ in the following two cases.

	\textup{Case 1.} If $m=k$, define
	\begin{equation*}
		g(v):=(\mathbf{1},1)_{a_m}.
	\end{equation*}

	\textup{Case 2.} If $1\leq m<k$, define
	\begin{equation*}
		g(v):=\begin{cases}
			(\mathbf{3},1)_{a_{m}}(\mathbf{1},1)_{a_{m+1}}\hat{v},\quad&\text{if}\ v=(\mathbf{2},1)_{a_{m}}(\mathbf{1},1)_{a_{m+1}}\hat{v},\\
			(\mathbf{1},1)_{a_{m}}(\mathbf{2},1)_{a_{m+1}}\hat{v},\quad&\text{if}\ v=(\mathbf{2},1)_{a_{m}}(\mathbf{3},1)_{a_{m+1}}\hat{v},\ a_{m+1}=1,\\
			(\mathbf{3},1)_{a_{m}}(\mathbf{3},1)_{a_{m+1}}\hat{v},\quad&\text{if}\ v=(\mathbf{2},1)_{a_{m}}(\mathbf{3},1)_{a_{m+1}}\hat{v},\ a_{m+1}>1,\\
			(\mathbf{3},1)_{a_{m}}(\mathbf{t},i-1)_{a_{m+1}}\hat{v},\quad&\text{if}\ v=(\mathbf{2},1)_{a_{m}}(\mathbf{t},i)_{a_{m+1}}\hat{v},i>1.
		\end{cases}
	\end{equation*}
	The admissibility rules show that $g$ is well defined. The words $v$ and $g(v)$ can differ only in their first two positions.
	\begin{remark}
		By Remark \ref{remark-f}, $\mathbf t(f(u))$ is either $\mathbf2$ or $\mathbf3$. Since $a_m>1$, the first symbol of $g(v)$ is admissible after $f(u)$. In the second line of Case 2, every admissible successor of type $\mathbf3$ is also an admissible successor of type $\mathbf2$. Thus $f(u)g(v)\in\Omega^\alpha_k$ in all cases.
	\end{remark}
	As in Lemma \ref{estimate-f}, we now estimate the change in length. In the notation $B_{\mathbf1 v}$ and $B_{\mathbf3g(v)}$ below, the continued fraction digits start at $a_m$, that is, the frequency is $[a_m,a_{m+1},\ldots]$.
	\begin{lemma}\label{estimate-g}
		With $v$ and $g$ as above, we have
		\begin{equation*}
			\frac{|B_{\mathbf{1}v}|}{|B_{\mathbf{3}g(v)}|}\leq\xi_2(\lambda\xi_1)^4a_m^3\Big(\frac{5}{\lambda}\Big)^{a_m}.
		\end{equation*}
	\end{lemma}
	\begin{proof}
		First suppose $m=k$. Then $\mathbf1v=\mathbf1(\mathbf2,1)_{a_m}$ and $\mathbf3 g(v)=\mathbf3(\mathbf1,1)_{a_m}$. By Lemma \ref{compare-polynomial} and $\sin(\pi/(a_m+2))\ge2/(a_m+2)$, we have
		\begin{align*}
			\frac{|B_{\mathbf{1}v}|}{|B_{\mathbf{3}g(v)}|}
			 &=\frac{|B_{\mathbf{1}(\mathbf{2},1)_{a_m}}|/|B_{\mathbf{1}}|}{|B_{\mathbf{3}(\mathbf{1},1)_{a_m}}|/|B_{\mathbf{3}}|}\cdot\frac{|B_{\mathbf{1}}|}{|B_{\mathbf{3}}|}\\
			&\leq\xi_1\Big(\frac{5}{\lambda}\Big)^{a_m}\cdot\left(\xi_1(a_{m}+2)\csc^2\frac{\pi}{a_{m}+2}\right)\leq(\lambda\xi_1)^2a_m^3\Big(\frac{5}{\lambda}\Big)^{a_m}.
		\end{align*}

		Now suppose $1\le m<k$. Write $v=v_1v_2\hat v$ and $g(v)=\tilde v_1\tilde v_2\hat v$. Proposition \ref{bco-cor} gives
		\begin{align*}
			\frac{|B_{\mathbf{1}v}|}{|B_{\mathbf{3}g(v)}|}&=\frac{|B_{\mathbf{1}v_1v_2\hat{v}}|/|B_{\mathbf{1}v_1v_2}|}{|B_{\mathbf{3}\tilde{v}_1\tilde{v}_2\hat{v}}|/|B_{\mathbf{3}\tilde{v}_1\tilde{v}_2}|}\cdot\frac{|B_{\mathbf{1}v_1v_2}|}{|B_{\mathbf{3}\tilde{v}_1\tilde{v}_2}|}\leq\xi_2\cdot\frac{|B_{\mathbf{1}v_1v_2}|}{|B_{\mathbf{3}\tilde{v}_1\tilde{v}_2}|}.
		\end{align*}

		It remains to estimate $|B_{\mathbf{1}v_1v_2}|/|B_{\mathbf{3}\tilde{v}_1\tilde{v}_2}|$. We consider the four alternatives in the definition of $g$.

		\textup{Case 1.} Suppose $v_1v_2=(\mathbf2,1)_{a_m}(\mathbf1,1)_{a_{m+1}}$. Then $\tilde v_1\tilde v_2=(\mathbf3,1)_{a_m}(\mathbf1,1)_{a_{m+1}}$. By Lemma \ref{compare-polynomial},
		\begin{align*}
			\frac{|B_{\mathbf{1}v_1v_2}|}{|B_{\mathbf{3}\tilde{v}_1\tilde{v}_2}|}&=\frac{|B_{\mathbf{1}(\mathbf{2},1)_{a_{m}}(\mathbf{1},1)_{a_{m+1}}}|/|B_{\mathbf{1}(\mathbf{2},1)_{a_{m}}}|}{|B_{\mathbf{3}(\mathbf{3},1)_{a_{m}}(\mathbf{1},1)_{a_{m+1}}}|/|B_{\mathbf{3}(\mathbf{3},1)_{a_{m}}}|}\cdot\frac{|B_{\mathbf{1}(\mathbf{2},1)_{a_{m}}}|/|B_{\mathbf{1}}|}{|B_{\mathbf{3}(\mathbf{3},1)_{a_{m}}}|/|B_{\mathbf{3}}|}\cdot\frac{|B_{\mathbf{1}}|}{|B_{\mathbf{3}}|}\\
			&\leq \xi_1^2\cdot\Big(\xi_1(\frac{5}{\lambda})^{a_{m}}\cdot\xi_1(a_{m}+2)\csc^2\frac{\pi}{a_{m}+2}\Big)\cdot1\leq\lambda\xi_1^4a_m^3\Big(\frac{5}{\lambda}\Big)^{a_m}.
		\end{align*}

		\textup{Case 2.} Suppose $v_1v_2=(\mathbf2,1)_{a_m}(\mathbf3,1)_{a_{m+1}}$ and $a_{m+1}=1$. Then $\tilde v_1\tilde v_2=(\mathbf1,1)_{a_m}(\mathbf2,1)_1$. By Lemma \ref{compare-polynomial},
		\begin{align*}
			\frac{|B_{\mathbf{1}v_1v_2}|}{|B_{\mathbf{3}\tilde{v}_1\tilde{v}_2}|}&=\frac{|B_{\mathbf{1}(\mathbf{2},1)_{a_{m}}(\mathbf{3},1)_{1}}|/|B_{\mathbf{1}(\mathbf{2},1)_{a_{m}}}|}{|B_{\mathbf{3}(\mathbf{1},1)_{a_{m}}(\mathbf{2},1)_{1}}|/|B_{\mathbf{3}(\mathbf{1},1)_{a_{m}}}|}\cdot\frac{|B_{\mathbf{1}(\mathbf{2},1)_{a_{m}}}|/|B_{\mathbf{1}}|}{|B_{\mathbf{3}(\mathbf{1},1)_{a_{m}}}|/|B_{\mathbf{3}}|}\cdot\frac{|B_{\mathbf{1}}|}{|B_{\mathbf{3}}|}\\
			&\leq (\lambda\xi_1)^2\cdot\Big(\xi_1(\frac{5}{\lambda})^{a_{m}}\cdot\xi_1(a_{m}+2)\csc^2\frac{\pi}{a_{m}+2}\Big)\cdot1\leq(\lambda\xi_1)^4a_m^3\Big(\frac{5}{\lambda}\Big)^{a_m}.
		\end{align*}

		\textup{Case 3.} Suppose $v_1v_2=(\mathbf2,1)_{a_m}(\mathbf3,1)_{a_{m+1}}$ and $a_{m+1}>1$. Then $\tilde v_1\tilde v_2=(\mathbf3,1)_{a_m}(\mathbf3,1)_{a_{m+1}}$. By Lemma \ref{compare-polynomial},
		\begin{align*}
			\frac{|B_{\mathbf{1}v_1v_2}|}{|B_{\mathbf{3}\tilde{v}_1\tilde{v}_2}|}&=\frac{|B_{\mathbf{1}(\mathbf{2},1)_{a_{m}}(\mathbf{3},1)_{a_{m+1}}}|/|B_{\mathbf{1}(\mathbf{2},1)_{a_{m}}}|}{|B_{\mathbf{3}(\mathbf{3},1)_{a_{m}}(\mathbf{3},1)_{a_{m+1}}}|/|B_{\mathbf{3}(\mathbf{3},1)_{a_{m}}}|}\cdot\frac{|B_{\mathbf{1}(\mathbf{2},1)_{a_{m}}}|/|B_{\mathbf{1}}|}{|B_{\mathbf{3}(\mathbf{3},1)_{a_{m}}}|/|B_{\mathbf{3}}|}\cdot\frac{|B_{\mathbf{1}}|}{|B_{\mathbf{3}}|}\\
			&\leq \xi_1^2\cdot\Big(\xi_1(\frac{5}{\lambda})^{a_{m}}\cdot\xi_1(a_{m}+2)\csc^2\frac{\pi}{a_{m}+2}\Big)\cdot1\leq\lambda\xi_1^4a_m^3\Big(\frac{5}{\lambda}\Big)^{a_m}.
		\end{align*}

		\textup{Case 4.} Suppose $v_1v_2=(\mathbf2,1)_{a_m}(\mathbf t,i)_{a_{m+1}}$ with $i>1$. Then $\tilde v_1\tilde v_2=(\mathbf3,1)_{a_m}(\mathbf t,i-1)_{a_{m+1}}$. Using Lemma \ref{compare-polynomial} and the sine estimate in Case 4 of the proof of Lemma \ref{estimate-f}, we obtain
		\begin{align*}
			\frac{|B_{\mathbf{1}v_1v_2}|}{|B_{\mathbf{3}\tilde{v}_1\tilde{v}_2}|}&=\frac{|B_{\mathbf{1}(\mathbf{2},1)_{a_{m}}(\mathbf{t},i)_{a_{m+1}}}|/|B_{\mathbf{1}(\mathbf{2},1)_{a_{m}}}|}{|B_{\mathbf{3}(\mathbf{3},1)_{a_{m}}(\mathbf{t},i-1)_{a_{m+1}}}|/|B_{\mathbf{3}(\mathbf{3},1)_{a_{m}}}|}\cdot\frac{|B_{\mathbf{1}(\mathbf{2},1)_{a_{m}}}|/|B_{\mathbf{1}}|}{|B_{\mathbf{3}(\mathbf{3},1)_{a_{m}}}|/|B_{\mathbf{3}}|}\cdot\frac{|B_{\mathbf{1}}|}{|B_{\mathbf{3}}|}\\
			&\leq 4\xi_1^2\cdot\Big(\xi_1(\frac{5}{\lambda})^{a_{m}}\cdot\xi_1(a_{m}+2)\csc^2\frac{\pi}{a_{m}+2}\Big)\cdot1\leq(\lambda\xi_1)^4a_m^3\Big(\frac{5}{\lambda}\Big)^{a_m}.
		\end{align*}
		Combining the four estimates with bounded covariation proves the lemma.
	\end{proof}

	\subsubsection{Proof of Lemma \ref{no-2}}

	\begin{proof}[Proof of Lemma \ref{no-2}]
		Take $C_2=(\lambda\xi_1\xi_2)^8$. Suppose that $a_m\geq C_2$ and $\mathbf t(w_m)=\mathbf2$ for some $1\le m\le k$. Let $\hat w=f(u)g(v)\in\Omega^\alpha_k$. Applying Proposition \ref{bco-cor} separately to the suffixes $v$ and $g(v)$, and then using Lemmas \ref{estimate-f} and \ref{estimate-g}, we obtain
		\begin{align*}
			\frac{|B_{w}|}{|B_{\hat{w}}|}&=\frac{|B_{uv}|}{|B_{f(u)g(v)}|}=\frac{|B_{uv}|/|B_{\mathbf{1}v}|}{|B_{f(u)g(v)}|/|B_{\mathbf{3}g(v)}|}\cdot\frac{|B_{\mathbf{1}v}|}{|B_{\mathbf{3}g(v)}|}\\
			&\leq\xi_2^2\cdot\frac{|B_{u}|/|B_{\mathbf{1}}|}{|B_{f(u)}|/|B_{\mathbf{3}}|}\cdot\frac{|B_{\mathbf{1}v}|}{|B_{\mathbf{3}g(v)}|}=\xi_2^2\cdot\frac{|B_{u}|}{|B_{f(u)}|}\cdot\frac{|B_{\mathbf{1}v}|}{|B_{\mathbf{3}g(v)}|}\\
			&\leq\xi_2^2\lambda^2\xi_1^4\cdot\xi_2(\lambda\xi_1)^4a_m^3\Big(\frac{5}{\lambda}\Big)^{a_m}
			 \leq C_2 a_m^3\Big(\frac{5}{\lambda}\Big)^{a_m}.
		\end{align*}
		Since $\lambda\ge24$ and $a_m\geq C_2$, the last expression is at most $a_m^4/4^{a_m}<1/2$. Thus $|B_w|<|B_{\hat w}|/2$, contradicting the maximality of $B_w$.

		Finally, if $0\le m\le k-1$ and $a_{m+1}\geq C_2$, then $\mathbf t(w_{m+1})\ne\mathbf2$. The admissibility rules imply that $\mathbf t(w_m)\ne\mathbf1$. By Definition \ref{def-band}, we conclude that $h_m=x_m$.
	\end{proof}

\end{document}